\documentclass[12pt,a4paper]{amsart}

\usepackage[T1]{fontenc}
\usepackage[utf8]{inputenc}
\usepackage{amssymb,amsmath,amsthm}
\usepackage{mathtools}
\usepackage{mathpazo}
\usepackage[shortlabels]{enumitem}
\usepackage[dvipsnames]{xcolor}
\usepackage[colorlinks=true,linkcolor=blue,urlcolor=blue,citecolor=blue]{hyperref}
\usepackage{geometry}
\usepackage{fourier}

\newtheorem{theorem}{Theorem}[section]
\newtheorem{proposition}[theorem]{Proposition}
\newtheorem{lemma}[theorem]{Lemma}
\newtheorem{corollary}[theorem]{Corollary}
\theoremstyle{definition}
\newtheorem{remark}[theorem]{Remark}

\newcommand{\N}{\mathbb{N}}
\newcommand{\Z}{\mathbb{Z}}
\newcommand{\Q}{\mathbb{Q}}
\newcommand{\R}{\mathbb{R}}
\newcommand{\C}{\mathbb{C}}
\newcommand{\D}{\mathbb{D}}
\newcommand{\T}{\mathbb{T}}
\newcommand{\Cp}{\C_{+}}
\newcommand{\Hi}{\mathcal{H}_{\infty}}
\newcommand{\Hd}{\mathcal{H}_{2}}
\newcommand{\Hp}[1]{\mathcal{H}_{#1}}
\newcommand{\Car}{\mathcal{C}}
\newcommand{\Cinv}{\mathcal{C}_{\mathrm{inv}}}
\newcommand{\Au}{\mathcal{A}(\Cp)}
\newcommand{\Bq}[1]{\mathcal{B}_{#1}}
\newcommand{\norminf}[1]{\lVert #1\rVert_{\infty}}
\newcommand{\normd}[1]{\lVert #1\rVert_{\Hd}}
\newcommand{\normp}[2]{\lVert #1\rVert_{\Hp{#2}}}
\newcommand{\normB}[2]{\lVert #1\rVert_{B^{#2}}}
\DeclareMathOperator{\Rea}{Re}

\newcommand{\cl}[1]{\overline{#1}}
\newcommand{\om}{\omega}
\newcommand{\Mt}[2][T]{M_{#1}(#2)}
\newcommand{\ud}{\overline{d}}

\title{The Carlson class of bounded Dirichlet series}
\thanks{Partially supported by CONICET PIP 11220250100329CO and UBACYT 20020250200096BA. The second author has a doctoral fellowship from CONICET.}
\author{Daniel Carando }
\author{Florencia Marchesano}

\address{Departamento de Matemática, FCEN, Universidad de Buenos Aires, and IMAS
(UBA–CONICET), Buenos Aires, Argentina.}
\email{dcarando@dm.uba.ar} \email{fmarchesano@dm.uba.ar}


\begin{document}

\begin{abstract}
Carlson's theorem computes the mean square of a bounded Dirichlet series on every vertical
line $\operatorname{Re} s=\sigma>0$, and Saksman and Seip showed that the corresponding
identity may fail on the imaginary axis. We study the class $\mathcal{C}$ of bounded
Dirichlet series for which it holds. We characterize $\mathcal{C}$ by approximation
properties of the boundary values in Besicovitch seminorms. We show that it is a closed
subalgebra of $\mathcal{H}_\infty$ which is stable under holomorphic functional calculus,
under holomorphic preimages and under cancellation of its non-zero elements, and we prove
that the exponent $2$ can be replaced by any $p\ge1$. We also study the \emph{Carlson sets}:
those $A\subset\mathbb{N}$ for which every bounded Dirichlet series supported in $A$ lies in
$\mathcal{C}$. For example, we give conditions on the prime factorisations of the elements of $A$ which ensure that $A$ is a Carlson set, and conditions under which a countable union of Carlson sets is again a Carlson set. Moreover, every
bounded Dirichlet series with multiplicative coefficients also lies in $\mathcal{C}$.
Finally, we locate $\mathcal{C}$ in a strict chain of subalgebras of $\mathcal{H}_\infty$.
\end{abstract}

\maketitle

 \tableofcontents
\section{Introduction and main results}\label{sec:intro}

Let $\Hi$ be the Banach algebra of Dirichlet series $f(s)=\sum_{n \in \N}a_nn^{-s}$ that converge on the right half-plane $\Cp=\{s \in \C : \Rea s>0\}$ and define a bounded function there, endowed with the supremum norm \[\norminf{f}= \sup_{s \in \Cp} |f(s)|.\] By Bohr's theorem \cite{Bohr13} (see also \cite{DGMS19,QQ13}) the series in $\Hi$
converge uniformly on every half-plane $\Rea s\ge\delta>0$, and a classical result of
Carlson \cite{Carlson22} (see also \cite{DGMS19,QQ13}) gives the mean square of $f$ on each interior vertical line:
\begin{equation}\label{eq:carlson}
  \lim_{T\to\infty}\frac1{2T}\int_{-T}^{T}|f(\sigma+it)|^2\,dt=\sum_{n \in \N}|a_n|^2n^{-2\sigma}\,,
  \qquad \sigma>0\,.
\end{equation}
Let $\Hd$ be the space of Dirichlet series whose coefficients are square-summable: \[\Hd:= \left\{ \sum_{n \in \N} a_n n^{-s} : \sum_{n \in \N} |a_n|^2 < \infty \right\}.\] 
With the natural inner product, $\Hd$ is a Hilbert space. Moreover,  $\normd f\le\norminf f$ for every  $f \in \Hi$.
By Fatou's theorem for the half-plane (see, e.g., \cite[Ch.~I, \S5]{Garnett07}), if $f \in \Hi$, then $f$ has non-tangential boundary values at almost every point of the imaginary axis; in
particular,
\begin{equation}\label{eq:fatou}
  f(it)=\lim_{\sigma\to0^+}f(\sigma+it)\qquad\text{for almost every } t\in\R .
\end{equation}
It is then natural to ask whether \eqref{eq:carlson} holds also  at $\sigma=0$ (see  \cite{Hedenmalm04}), that is, whether
\begin{equation}\label{eq:boundary}
  \lim_{T\to\infty}\frac1{2T}\int_{-T}^{T}|f(it)|^2\,dt=\sum_{n \in \N}|a_n|^2 \,.
\end{equation}
Saksman and Seip \cite{SaksmanSeip09} showed that this is not the case in general: there are
$f\in\Hi$ for which the means $\frac1T\int_0^T|f(it)|^2\,dt$ do not converge as $T\to\infty$,
and there are singular inner functions in $\Hi$ (so that $|f(it)|=1$ a.e.\ and the left-hand
side of \eqref{eq:boundary} equals $1$) with $\normd f$ arbitrarily small. Their examples
involve only the primes $2$ and $3$, both with unbounded powers (see Remark~\ref{rem:symmetric}).

We write $\Car$ for the set of all $f\in\Hi$ satisfying \eqref{eq:boundary}, and we call it
the \emph{Carlson class}. In this paper we study the class $\Car$: its structure, conditions ensuring membership in it, and its position among other natural subalgebras of $\Hi$. We have four main goals.

Our first goal is to describe $\Car$ intrinsically. To state the result we need some
notation. For a bounded measurable function $h$ on the imaginary axis and $0<p<\infty$ we
write
\[
  \Mt{h;p}:=\frac1{2T}\int_{-T}^{T}|h(it)|^p\,dt\,,\qquad
  \normB hp:=\Big(\limsup_{T\to\infty}\Mt{h;p}\Big)^{1/p}\,,
\]
the latter being the \emph{Besicovitch seminorm}. We also write $f_\sigma:=f(\cdot+\sigma)$ for the
\emph{horizontal translate} of $f$, and $\normp fp$ for the norm of $f$ in the Hardy space $\Hp p$ (see Section~\ref{sec:prelim}). Let us point out that the
failure of \eqref{eq:boundary} always occurs from the same side, since
$$\liminf_{T \to \infty} \Mt{f;2}\ge\normd f^2$$ for every $f\in\Hi$, as observed by Saksman and Seip
\cite{SaksmanSeip09} for one-sided means (see Proposition~\ref{prop:onesided}).

Our first result (Proposition~\ref{prop:char}) characterizes the functions in $\Car$ as
those whose boundary values can be well approximated, in Besicovitch seminorms, by Dirichlet
polynomials or by their horizontal translates.
In particular, $\Car$ contains every Dirichlet series which converges uniformly on $\Cp$ (see also the beginning of Section~\ref{sec:sets}).
It is worth pointing out that the exponent $2$ in the definition of $\Car$
plays no role: if $$\lim_{T \to \infty} \Mt{f;p}=\normp fp^{\,p}$$ for some $p\ge1$, then the same holds for
every $p\in(0,\infty)$, and in particular $f\in\Car$ (see Proposition~\ref{prop:otherexponents}).

Our second goal concerns the algebraic structure of $\Car$. The following theorem, which we
prove in Section~\ref{sec:structure}, collects its main algebraic properties, while
Proposition~\ref{prop:transl} presents some elementary stability properties.

\begin{theorem}\label{thm:algebra nuevo}
$\Car$ is a closed subalgebra of $\Hi$ containing the Dirichlet polynomials, and it is \emph{full}:
if $f_1,\dots,f_k\in\Car$ and $\Phi$ is holomorphic on a neighbourhood of the closure of
$\left\{(f_1(s),\dots,f_k(s)):\ s\in\Cp \right\}$, then $\Phi(f_1,\dots,f_k)\in\Car$. Moreover, for
$f\in\Hi$:
\begin{enumerate}[(a)]
\item\label{alg:a} if $f\in\Car$, $f\not\equiv0$, and $g\in\Hi$, then $fg\in\Car$ if and only
if $g\in\Car$;
\item\label{alg:b} if $\Phi$ is holomorphic and non-constant on a disc $\{z \in \C : |z|<R\}$ with
$R>\norminf f$, then $\Phi\circ f\in\Car$ if and only if $f\in\Car$.
\end{enumerate}
\end{theorem}

In particular, $1/f\in\Car$ whenever $f\in\Car$ is bounded below on $\Cp$, and $f^k\in\Car$
(for some $k\ge1$) or $e^f\in\Car$ if and only if $f\in\Car$.
Note that $\Car$ is not weak-$*$ closed: by Carlson's theorem $f_\sigma\in\Car$ for every
$f\in\Hi$ and every $\sigma>0$, so every element of $\Hi$ is a bounded pointwise (and weak-$*$)
limit of elements of $\Car$ (see Proposition~\ref{prop:transl}).

There are conditions on the coefficients that ensure that a Dirichlet series belongs to
$\Car$: the most obvious is to take absolutely summable coefficients. As a second example, we consider the multiplicative structure of the coefficients. Recall that a sequence $(a_n)_{n \in \N}$ is \emph{multiplicative} if $a_{mn}=a_ma_n$
whenever $m$ and $n$ are coprime. As a consequence of Theroem \ref{thm:algebra nuevo}, we have the following.

\begin{proposition}\label{prop-multcoef}
Every $f\in\Hi$ with multiplicative coefficients belongs
to $\Car$.    
\end{proposition}

Our third goal is to study \emph{Carlson sets}: these are the sets $A\subset\N$
such that every $f\in\Hi$ \emph{supported in} $A$ (that is, with $a_n=0$ for $n\notin A$) belongs
to $\Car$. Some of them are elementary:
sets whose logarithms are linearly independent over $\Q$, sets of bounded total degree
$\Omega(n)\le d$, the powers $\{m^k : k \geq 0\}$ of a single integer, and lacunary sets (see
Proposition~\ref{prop:elementary} and the comments before it). 

More interestingly, we show that sets in which
 one prime may appear with arbitrary exponents while  the rest has bounded degree are Carlson sets. Let us write 
 $\Hi(A)$  for the set of $f\in\Hi$
supported in $A$. 
 For
a prime $q$ and $n=q^am$ with $\gcd(m,q)=1$, by the \emph{$q$-free degree} of
$n$ we simply mean $\Omega(m)$, and we let
\begin{equation}\label{eq-Bq}
  \Bq q:=\bigcup_{d\ge0}\Hi\bigl(\{q^am:\ a \geq 0, \gcd(m,q)=1,\ \Omega(m)\le d\}\bigr)
\end{equation}
be the class of bounded $q$-free degree. 

Another family of Carlson sets is obtained by gluing Carlson sets living on pairwise disjoint sets of primes together with a common free
prime. For a set $S$ of primes we
write $\langle S\rangle$ for the multiplicative semigroup generated by $S$.
The following theorem, which we prove in Section~\ref{sec:sets}, gives the precise statements
about these two families of sets.

\begin{theorem}\label{thm:sets}
\begin{enumerate}[(a)]
\item\label{sets:a}  For every prime $q$ and $d\in \N_0$,  $$\{q^am:\ a\geq 0, \ \gcd(m,q)=1,\ \Omega(m)\le d\}$$ is a Carlson set. In other words, $\Bq q\subset\Car$.

\item\label{sets:b} Let $q$ be a prime, $S_1,S_2,\dots$ pairwise disjoint finite sets of
primes not containing $q$, and $A_k\subset\{q^am: a \geq 0, \ m\in\langle S_k\rangle,\ m>1\}$ Carlson
sets. Then $\bigcup_{k\ge 1}A_k \cup \{q^a:\ a\ge0\}$ is a Carlson set.
\end{enumerate}
\end{theorem}

Part \ref{sets:b} produces Carlson sets with unbounded $q$-free degree for every $q$ (see
Corollary~\ref{cor:blocksets}). In Proposition \ref{prop extension} we present an extension of this result: rather than taking unions of Carlson sets, we give conditions under which the infinite sum of functions in $\Car$ stays in $\Car$.
We prove Theorem~\ref{thm:sets}\ref{sets:b} in
Section~\ref{sec:sets}, and 
then explain the changes needed for
Proposition \ref{prop extension}.

Finally, we compare $\Car$ and the algebras generated by our examples of Carlson sets with
other natural subalgebras of $\Hi$.
Let $\Au$ be the closure of the Dirichlet polynomials in $\Hi$, let $G$ be the closed
subalgebra generated by $\bigcup_q\Bq q$ (see \eqref{eq-Bq}), and let $G'$ be the closed subalgebra generated by
$\bigcup_q\Bq q$ together with all the \emph{frequency slices}
$$\{\psi(m^{-s}):\ \psi\in H^\infty(\D)\}, \quad m\ge2.$$ For a \emph{character} $\chi\in\T^\infty$, viewed
as a completely multiplicative unimodular function on $\N$, we write
$f_\chi=\sum_na_n\chi(n)n^{-s}$. The map $f\mapsto f_\chi$ is an isometric algebra
automorphism of $\Hi$ that also preserves $\normd\cdot$ and the support. Let us denote by $\Cinv$  the
set of $f\in\Hi$ such that $f_\chi\in\Car$ for every $\chi$. Once we know that $\Car$ is a closed subalgebra of $\Hi$, it is easy to check that so is $\Cinv$.

Through the Bohr lift, $\Hi$ and $\Au$ are the algebras
$H^\infty(B_{c_0})$ and $A_u(B_{c_0})$, whose Banach algebra
structure  has been widely studied (see, for example, 
\cite{aron2012cluster,aron1991spectra,aron2020gleason}). Here we
look at subalgebras defined by the behaviour on the imaginary axis.

\begin{theorem}\label{thm:picture}
All the inclusions in
\[
  \Au\subsetneq G\subsetneq G'\subsetneq\Cinv\subsetneq\Car\subsetneq\Hi
\]
hold.
\end{theorem}

The examples showing the inclusions are strict are, from left to right: $\psi(2^{-s})$ with $\psi$ a
non-constant singular inner function; $\psi(6^{-s})$ with $\psi$ a non-constant singular inner
function; the function
$\exp\bigl(\frac{w+1}{w-1}\bigr)$ evaluated at $w=\sum_{n \in \N}2^{-n}p_n^{-s}$; a suitable twist $g_\chi$ of a
Saksman--Seip example $g$; and $g$ itself. Every class in the chain except $\Car$ is invariant
under the maps $f\mapsto f_\chi$, and so is every class defined by a support condition.

Let us comment on the relation with recent work. Brevig, Kouroupis and Perfekt \cite{BKP25}
and Brevig and Kouroupis \cite{BK25} have studied the boundary values of Dirichlet series from
the point of view of almost periodicity. Their results on boundary means concern almost every
vertical limit function: for $f\in\Hi$ and almost every character $\chi$, the means of
$|f_\chi(it)|^p$ over $[-T,T]$ converge to $\normp fp^{\,p}$, $1\le p<\infty$ \cite[Theorem~2.5]{BKP25},
\cite[Corollary~3]{BK25}. In our language, $f_\chi\in\Car$ for almost every $\chi$, a fact that
we use in Section~\ref{sec:complement}. They also obtain Hardy--Stein and Littlewood--Paley
formulas which relate the means on the imaginary axis to integrals over $\Cp$
\cite[Theorem~1.1, Corollary~1.2 and Theorem~1.4]{BKP25}, and Andersson \cite{Andersson26} has
recently proved a Littlewood--Paley formula and a Hardy--Stein identity for almost every vertical
limit function $f_\chi$ of $f\in\Hp p$, $1\le p<\infty$ (see Section~\ref{sec:prelim}). For the imaginary axis itself, that
is, for $\chi=1$, they recall the examples of Saksman and Seip (one of which goes back, in a
slightly different setting, to Besicovitch \cite{Besicovitch27}; see \cite{BKP25}), but they do
not study which functions satisfy \eqref{eq:boundary}. This is the subject of the present
paper. Apart from the almost-everywhere statement just mentioned, the results stated above do
not appear in \cite{BKP25,BK25,Andersson26}. Let us also point out that the \emph{$p$-Carlson
sets} of \cite{Andersson26} are sets of characters attached to a given Dirichlet series, and are
not related to the Carlson sets $A\subset\N$ studied here.

The paper is organised as follows. Section~\ref{sec:prelim} fixes the notation and recalls
Carlson's theorem together with some known facts that we use throughout.
In Section~\ref{sec:structure}, we prove Proposition~\ref{prop:char}, Theorem~\ref{thm:algebra nuevo} and Proposition~\ref{prop-multcoef}. There we also give the approximation and domination criteria (Lemmas~\ref{lemma: approximation criterion} and \ref{lemma: domination criterion}), which are
the basic tools in the rest of the paper. Section~\ref{sec:sets} deals with
Carlson sets and Theorem~\ref{thm:sets}. 
Section~\ref{sec:complement} is devoted to
Theorem~\ref{thm:picture}. Finally, in Section~\ref{sec:exponents} we show that the exponent $2$
in the definition of $\Car$ can be replaced by any $p\ge1$.

\section{Preliminaries}\label{sec:prelim}
Throughout, $p_1=2<p_2=3<\cdots$ denote the primes, $\Omega(n)$ is the number of prime
factors of $n$ counted with multiplicity, and $v_p(n)$ is the exponent of $p$ in $n$.

For $f=\sum_{n \in \N} a_nn^{-s}\in\Hi$ we write $$\norminf f=\sup \left\{|f(s)|: s \in \Cp\right\} \text{ and }
\normd f^2=\sum_{n \in \N}|a_n|^2.$$ By Bohr's theorem, the partial sums of $f$ converge uniformly on
each half-plane $\Rea s\ge\delta>0$, so that for $\sigma>0$ the translate
$f_\sigma=f(\cdot+\sigma)$, whose coefficients are $a_nn^{-\sigma}$, is a uniform limit of
Dirichlet polynomials on the closed half-plane $\Rea s\ge0$. We shall also use Bohr's theorem
in the following form: if a Dirichlet series converges on some half-plane and its sum extends
to a bounded holomorphic function on $\Cp$, then the series converges on $\Cp$ (to that
extension), so that it belongs to $\Hi$ \cite{Bohr13} (see also \cite[Chapter~1]{DGMS19}). By
Fatou's theorem the non-tangential limits $f(it)$ exist for almost every $t\in\R$, so that
\eqref{eq:fatou} holds, and $|f(it)|\le\norminf f$.

Bohr's correspondence assigns to $n=\prod_kp_k^{\alpha_k}$ the monomial $z^\alpha$, and to $f$
its \emph{lift} $F(z)=\sum_na_nz^{\alpha(n)}$, a bounded holomorphic function on
$B_{c_0}=\D^\infty\cap c_0$ with $\sup_{B_{c_0}}|F|=\norminf f$ and $f(s)=F(2^{-s},3^{-s},\dots)$.
The lift has a \emph{boundary function} $F^*\in L^\infty(\T^\infty)$, namely the element of
$L^2(\T^\infty)$ with Fourier coefficient $a_n$ at $\alpha(n)$ and $0$ elsewhere, and
$\lVert F^*\rVert_{L^\infty}=\norminf f$. The map
\begin{equation}\label{eq:bohr-lift}
\begin{array}{rcl}
\Hi & \longrightarrow & H^\infty(\T^\infty) \\[2pt]
f & \longmapsto & F^*
\end{array}
\end{equation}
is a surjective multiplicative isometry (see \cite{HLS97} and \cite[Chapter~3]{DGMS19}).

For $1\le p<\infty$, the \emph{Hardy space} $\Hp p$ is the completion of the space of Dirichlet
polynomials with respect to the norm
\begin{equation}\label{eq:Hp}
\normp fp:=\lVert F^*\rVert_{L^p(\T^\infty)}
\end{equation}
(see \cite{Bayart02}). Through the Bohr lift, $\Hp p$ is isometrically isomorphic to
$H^p(\T^\infty)$, the closure in $L^p(\T^\infty)$ of the polynomials in the variables $w_k$. In particular, the two definitions of $\Hd$ given above coincide, and $\Hi\subset\Hp p$ with $\normp fp=\lVert F^*\rVert_{L^p(\T^\infty)}\le\norminf f$
for $f\in\Hi$. For $f\in\Hi$ we also use \eqref{eq:Hp} when $0<p<1$. Note that
$\normd{fg}=\lVert F^*G^*\rVert_{L^2(\T^\infty)}\le\norminf f\normd g$ for $f,g\in\Hi$.

We also record some known facts for future reference.
\begin{remark}\label{rem-proy-primos}
For a set $S$ of primes, $P_S$ denotes the projection onto the monomials that use only primes
in $S$. On the Bohr lift, $P_S$ amounts to setting the variables outside $S$ equal to $0$, or,
equivalently, to averaging over them on the torus. Hence $P_S$ is a contractive algebra
homomorphism of $\Hi$, and a contraction of $\Hd$ and of every $\Hp p$, $1\le p<\infty$. We write
$P_{\le N}=P_{\{p_1,\dots,p_N\}}$. If $f \in \Hi$, then $\lim_{N \to \infty} \normp{ f - P_{\leq N}f}p=0$
for every $0<p<\infty$. Note that for a finite $S$ the lift of $P_Sf$ is a bounded holomorphic
function of finitely many variables, but $P_Sf$ is not in general a Dirichlet polynomial.
\end{remark}

The \emph{Kronecker flow} is the map $$t\mapsto\om_t:=(p_k^{-it})_{k \in \N} \in\T^\infty,$$ which is a continuous
homomorphism $\R\to\T^\infty$ with dense range, and $$f(\sigma+it)=F\bigl((p_k^{-\sigma}\om_{t,k})_k\bigr)$$
for $\sigma>0$. Since $w\mapsto(p_k^{-\sigma}w_k)_{k \in \N}$ is a continuous map from $\T^\infty$ into
the ball $\{z\in c_0:\ \lVert z\rVert_\infty\le2^{-\sigma}\}$, the function
$F_\sigma(w):=F\bigl((p_k^{-\sigma}w_k)_k\bigr)$ is continuous on $\T^\infty$; it is the boundary
function of the lift of $f_\sigma$, and
\begin{equation}\label{eq:fsigma}
  f_\sigma(it)=F_\sigma(\om_t)\qquad\text{for every } t\in\R .
\end{equation}
The frequencies $\{ \log p_k\}_{k \in \N}$ are linearly independent over $\Q$ (unique
factorisation), and this gives the classical unique ergodicity property of the Kronecker flow
(see e.g.\ \cite{QQ13}).

\begin{lemma}[Kronecker--Weyl]\label{lem:KW}
For every continuous $G:\T^\infty\to\C$ we have
$$\frac1{2T}\int_{-T}^TG(\om_t)\,dt\to\int_{\T^\infty}G\,dm.$$
\end{lemma}

Recall from the introduction the means $\Mt{h;p}$ and the Besicovitch seminorms $\normB hp$.
For bounded measurable functions $g,h$ on the imaginary axis, H\"older's inequality and the
definitions give
\begin{equation}\label{eq:besic}
  \normB h1\le\normB h2,\qquad
  \normB h2^2\le M\normB h1\ \text{ if } |h|\le M,\qquad
  \normB{gh}p\le\norminf g\,\normB hp .
\end{equation}
So, for uniformly bounded families, $B^1$- and $B^2$-smallness are the same thing. Both
seminorms are dominated by $\norminf\cdot$. We can now state Carlson's theorem in the form we
shall use.

\begin{proposition}[Carlson]\label{prop:carlson}
If $S$ is a Dirichlet polynomial, then $$\lim_{T \to \infty} \Mt{S;2} = \normd S^2.$$ If $f$ converges on $\Cp$ and
is bounded on each half-plane $\Rea s\ge\delta>0$, then $$\lim_{T\to \infty} \Mt{f_\sigma;2}=\sum_{n \in \N}|a_n|^2n^{-2\sigma}$$
for every $\sigma>0$. In particular, for $f\in\Hi$,
\[
  \normd f^2=\lim_{\sigma\to0^+}\lim_{T\to\infty}\Mt{f_\sigma;2}\,,
\]
and $f_\sigma\in\Car$ for every $\sigma>0$.
\end{proposition}

So the question is whether the limits $\sigma\to0^+$ and $T\to\infty$ in
Proposition~\ref{prop:carlson} can be interchanged. 
The following result from \cite{SaksmanSeip09} will be used throughout the article. We give an alternative proof for every $1\le p<\infty$ in Section \ref{sec:exponents}.

\begin{proposition}[Saksman--Seip \cite{SaksmanSeip09}]\label{prop:onesided}
For every $f\in\Hi$,
\[
  \liminf_{T\to\infty}\Mt{f;2}\ \ge\ \normd f^{\,2}\,.
\]
Consequently, $f\in\Car$ if and only if $\limsup_{T \to \infty} \Mt{f;2}\le\normd f^2$, if and only if
$\normB f2=\normd f$.
\end{proposition}
\begin{remark}\label{rem:symmetric}
Our means over the line are always symmetric. This is no restriction:
Proposition~\ref{prop:onesided} holds equally for the means over $[0,T]$
(this is the form in which it is proved in \cite{SaksmanSeip09}) and, applying
it to $\overline{f(\overline s)}$, for the means over $[-T,0]$. Since the mean
over $[-T,T]$ is the average of these two, \eqref{eq:boundary} holds if and only
if the corresponding one-sided identity holds on both half-lines. This is how the examples of
\cite{SaksmanSeip09}, stated there for the means over $[0,T]$, give elements of
$\Hi\setminus\Car$. On the other hand, it says nothing about whether their symmetric means converge. Indeed, Saksman and Seip's construction can be modified to obtain Dirichlet series such that their means on $[0,T]$ do not converge while their symmetric means do. 
\end{remark}

The first part of the following known lemma can be found, for example,
in \cite[Section~2]{SaksmanSeip09} (in the one-sided version). The second part follows by linearity.
\begin{lemma}\label{lem:coef}
For $f\in\Hi$ and $N\in\N$,
\[
  a_N=\lim_{T\to\infty}\frac1{2T}\int_{-T}^{T}f(it)\,N^{it}\,dt\,.
\]
Consequently, for every Dirichlet polynomial $S=\sum_{n\le N}s_nn^{-s}$,
\[
  \lim_{T \to \infty}\frac1{2T}\int_{-T}^Tf(it)\overline{S(it)}\,dt\ = \sum_{n\le N}a_n\bar s_n\,.
\]
\end{lemma}

In other words, the boundary function $t\mapsto f(it)$ of every $f\in\Hi$ has the expected
Bohr--Fourier coefficients, and the Carlson identity \eqref{eq:boundary} can be seen as Parseval's identity for these coefficients. 
We shall also need the following weighted version of Lemma~\ref{lem:coef}, in which $F^*$ is
the boundary function of the Bohr lift of $f$ (see \eqref{eq:bohr-lift}).

\begin{lemma}\label{lem:coefw}
Let $f\in\Hi$ and let $g\colon \T^\infty \to \C$ be continuous. Then
\[
  \lim_{T\to\infty}\frac1{2T}\int_{-T}^{T}g(\om_t)\,f(it)\,dt=\int_{\T^\infty}g (w)\,F^*(w)\,d w \,.
\]
\end{lemma}

\begin{proof}
    We begin by proving the formula for characters on $\T^\infty$. Suppose then that $$g(w)= \prod_{k=1}^\infty w_k^{\alpha_k}=:w^\alpha$$ for some $\alpha \in \Z ^{(\N)}$ (note that the product is finite), and let $R= \prod_{k=1}^\infty p_k^{-\alpha_k} \in \Q_{>0}$. Suppose that $f(s)=\sum_{n \in \N} a_n n^{-s}$ for every $s \in \Cp$. On the one hand,
    \begin{equation*}
        \int_{\T^\infty}g (w)\,F^*(w)\,d w \,=\int_{\T^\infty} w^\alpha \,F^*(w)\,d w \, = \widehat{F^*}(- \alpha)= \begin{cases}
         a_{R} & \text{ if } -\alpha \in \N_0^{(\N)} ,\\
         0 & \text{ otherwise.}
    \end{cases}
    \end{equation*}
    On the other hand, if $R \in \N$ (that is, if $-\alpha \in \N_0^{(\N)}$), by Lemma~\ref{lem:coef} we have
    \[
  \lim_{T\to\infty}\frac1{2T}\int_{-T}^{T}g(\om_t)\,f(it)\,dt= \lim_{T\to\infty}\frac1{2T}\int_{-T}^{T} R^{it}\,f(it)\,dt = a_R. \]
  Otherwise, suppose that $R \notin \N$ and write $R=\frac{M}{N}$ with $M,N \in \N$ coprime. Consider the Dirichlet series $\widetilde{f}(s)= N^{-s}f(s) \in \Hi$. Again by Lemma~\ref{lem:coef}, we have
   \[ \lim_{T\to\infty}\frac1{2T}\int_{-T}^{T}g(\om_t)\,f(it)\,dt = \lim_{T\to\infty}\frac1{2T}\int_{-T}^{T}M^{it}\,\widetilde{f}(it)\,dt = 0,\] since the coefficients of $\widetilde{f}$ vanish outside the multiples of $N$, and $N \nmid M$.

   By the linearity of the integral and what we have just proved, we obtain the result when $g$ is a trigonometric polynomial on $\T^\infty$ (that is, a finite linear combination of characters of $\T^\infty$).

   Finally, both sides of the formula define linear functionals of $g$ bounded by
   $\norminf f\,\lVert g\rVert_{C(\T^\infty)}$ (uniformly in $T$ on the left-hand side), so the
   result for a continuous function $g$ on $\T^\infty$ follows from the density of the
   trigonometric polynomials in $C(\T^\infty)$.
\end{proof}

Finally, for $A\subset\N$ we write $\Hi(A)$ for the set of $f\in\Hi$ with $a_n=0$ for
$n\notin A$, and we say that $A$ is a \emph{Carlson set} if $\Hi(A)\subset\Car$.

\section{The structure of $\Car$}\label{sec:structure}

\subsection{Necessary and sufficient conditions}

In this section we prove several useful results that give necessary and sufficient conditions
for a function in $\Hi$ to belong to the Carlson class. Recall that $f_\sigma=f(\cdot+\sigma)$
denotes the horizontal translate of $f$.

\begin{proposition}
    \label{prop:char}
For $f\in\Hi$ the following are equivalent:
\begin{enumerate}[label=(\roman*)]
\item\label{char:i} $f\in\Car$;
\item\label{char:ii} $f-S \in \Car$ for every Dirichlet polynomial $S$;
\item\label{char:iii} $\normB{f-S_K}2\to0$ for every sequence of Dirichlet polynomials $(S_K)_{K \in \N}$ with $\normd{f-S_K}\to0$;
\item\label{char:iv} $\normB{f-S_K}1\to0$ for some sequence of Dirichlet polynomials $(S_K)_{K \in \N}$ with $\sup_{K \in \N}\norminf{S_K}<\infty$ and $\normd{f-S_K}\to0$;
\item\label{char:v} $\normB{f-f_\sigma}1\to0$ as $\sigma\to0^+$.
\end{enumerate}
\end{proposition}

Loosely speaking, $\Car$ is the class of bounded Dirichlet series whose boundary values are
Besicovitch almost periodic with the expected spectrum and coefficients, and \ref{char:v} says that the passage to the boundary is continuous in the Besicovitch seminorm exactly for
these series.

For the proof of Proposition \ref{prop:char}, we need the following result, which allows us to approximate functions in $\Hi$ by Dirichlet polynomials whose norms in $\Hi$ are uniformly bounded.

\begin{lemma}\label{lem:fejer}
For every $f\in\Hi$ there exist Dirichlet
polynomials $S_K$ with $\norminf{S_K}\le\norminf f$
and $\lim_{K \to \infty}\normd{f-S_K}=0$. Consequently, $\lim_{K \to \infty}\normp{f-S_K}p=0$ for every \penalty -300  $0<p<\infty$.
\end{lemma}
\begin{proof}
Recall from Remark \ref{rem-proy-primos} that $\norminf{P_{\le K}f} \leq \norminf f$ for all $K \in \N$, and that $\lim_{K \to \infty} \normd{ f - P_{\leq K}f}=0$.  However, $P_{\le K}f$ is in general not a Dirichlet polynomial. Fix $K\in\N$. Let $g_K \in  H_\infty \left(\T^{K}\right)$  be the function corresponding to $P_{\le K}f$ via the Bohr transform.

For $n\in\N$, let $\sigma_n^K g_K$ be the $n$-th Fej\'er polynomial of $g_K$
\cite[Section~5.4]{DGMS19}. It is an analytic trigonometric polynomial because $g_K \in  H_\infty \left(\T^{K}\right)$. By \cite[Lemma~5.21]{DGMS19}, $\norminf{\sigma_n^K g_K} \le \norminf{g_K}$
and, by \cite[Lemma~5.23]{DGMS19}, $\lim_{n \to \infty}\left\| g_K-\sigma_{n}^K g_K \right\|_{L_2\left(\T^K\right)}=0$. Choose $n_K$ such that
$\lVert g_K-\sigma_{n_K}^K g_K\rVert_{L_2(\T^K)}<1/K$. Taking $S_K \in \Hi$ to be the Dirichlet polynomial corresponding to $\sigma_{n_K}^K g_K$ via the Bohr transform yields the desired result for $p=2$.

Finally,  $\normp{f-S_K}p\le\normd{f-S_K}$ for $0<p\le2$, while for $2<p<\infty$
\[\normp{f-S_K}p^p \le\norminf{f-S_K}^{p-2}\,\normd{f-S_K}^2
  \le\bigl(2\norminf f\bigr)^{p-2}\normd{f-S_K}^2 .\]
In both cases, $\lim_{K \to \infty} \normp{f-S_K}p=0$.
\end{proof}

\begin{proof}[Proof of Proposition \ref{prop:char}]

\ref{char:i}$\Rightarrow$\ref{char:ii} Let $f(s)= \sum_{n \in \N} a_n n^{-s}$ and $S(s)= \sum_{n=1}^N b_n n^{-s}$, for every $s \in \Cp$. Then,
 $$\Mt{f-S;2}= \Mt {f; 2} - 2 \Rea \left( \frac{1}{2T} \int_{-T}^T f(it)\overline{S(it)} \, dt \right) + \Mt {S;2}.$$
 By Lemma~\ref{lem:coef},
 $$\frac{1}{2T} \int_{-T}^T f(it)\overline{S(it)} \, dt = \sum_{n=1}^N \overline{b_n} \frac{1}{2T} \int_{-T}^T f(it)  n^{it} \, dt \xrightarrow{T \to \infty} \sum_{n=1}^N \overline{b_n} a_n.$$
Therefore, by the hypothesis and by Proposition~\ref{prop:carlson}
$$\lim_{T \to \infty} \Mt{f-S;2}= \normd f^2 - 2 \Rea \left( \sum_{n=1}^N \overline{b_n} a_n \right) + \normd S ^2 = \normd{f-S} ^2.$$

\ref{char:ii}$\Rightarrow$\ref{char:iii} is clear, since by \ref{char:ii} and
Proposition~\ref{prop:onesided} we have $\normB{f-S_K}2=\normd{f-S_K}$. The implication
\ref{char:iii}$\Rightarrow$\ref{char:iv} follows from Lemma~\ref{lem:fejer} and
\eqref{eq:besic}.

For \ref{char:iv}$\Rightarrow$\ref{char:i}, with $M=\sup_{K \in \N} \norminf{S_K}$ we
have $$\bigl||f(it)|^2-|S_K(it)|^2\bigr|\le(\norminf f+M)|f(it)-S_K(it)|$$ for a.e. $t \in \R$, so
\[\limsup_{T \to \infty} \Mt{f;2}\le\normd{S_K}^2+(\norminf f+M)\normB{f-S_K}1\to\normd f^2\,,\]
and Proposition~\ref{prop:onesided} concludes. Notice that
\ref{char:iii}$\Rightarrow$\ref{char:i} holds without any uniform bound, by the triangle
inequality for $\normB\cdot2$.

For \ref{char:ii}$\Rightarrow$\ref{char:v}, let $S$ be a Dirichlet polynomial. Then
\[
  \normB{f-f_\sigma}2\le\normB{f-S}2+\normB{S-S_\sigma}2+\normB{S_\sigma-f_\sigma}2 .
\]
The first term equals $\normd{f-S}$ by \ref{char:ii}, the second tends to $0$ as
$\sigma\to0^+$ (since $\norminf{S-S_\sigma}\le\sum_n|b_n|(1-n^{-\sigma})$ if
$S=\sum_nb_nn^{-s}$), and the third is at most $\normd{f-S}$ by
Proposition~\ref{prop:carlson} applied to $(f-S)_\sigma$. Hence, by \eqref{eq:besic},
$\limsup_{\sigma\to0^+}\normB{f-f_\sigma}1\le2\normd{f-S}$, which can be made as small as we
wish.

Finally, for \ref{char:v}$\Rightarrow$\ref{char:i}, note that, since
$|f_\sigma(it)|\le\norminf f$,
\[
  \bigl||f(it)|^2-|f_\sigma(it)|^2\bigr|\le2\norminf f\,|f(it)-f_\sigma(it)|
  \qquad\text{for a.e.\ }t\in\R .
\]
As $f_\sigma\in\Car$ by Proposition~\ref{prop:carlson}, and $\normd{f_\sigma}\le\normd f$,
\[
  \limsup_{T\to\infty}\Mt{f;2}\le\normd{f_\sigma}^2+2\norminf f\,\normB{f-f_\sigma}1
  \le\normd f^2+2\norminf f\,\normB{f-f_\sigma}1 .
\]
Letting $\sigma\to0^+$ and using \ref{char:v}, we obtain
$\limsup_{T \to \infty} \Mt{f;2}\le\normd f^2$, and we conclude by Proposition~\ref{prop:onesided}.
\end{proof}

The following elementary lemmas provide sufficient conditions for a Dirichlet series to belong to the Carlson class and will be used throughout the article. The first one is an approximation criterion and the second one is a domination criterion.

\begin{lemma} \label{lemma: approximation criterion}
Let $f\in\Hi$ and let $f_K\in\Car$ with $\normd{f_K}\to\normd f$. If either
\begin{enumerate}[label=\alph*)]
    \item \label{approx:a} $\normB{f-f_K}2\to0$, or
    \item \label{approx:b} $\sup_{K \in \N} \norminf{f_K}<\infty$ and $\normB{f-f_K}1\to0$,
\end{enumerate}
then $f\in\Car$. In particular, $\Car$ is closed in $\Hi$.
\end{lemma}

\begin{proof}
If $\normB{f-f_K}2\to0$, the result in $a)$ is immediate from the inequality $$\normB f2 \leq \normB{f-f_K}2 + \normB{f_K}2$$ and Proposition~\ref{prop:onesided}.

For $b)$, the proof is the same as \ref{char:iv}$\Rightarrow$\ref{char:i} of  Proposition~\ref{prop:char} (note that we do not use that $S_K$ is a Dirichlet polynomial in that proof).
\end{proof}

\begin{remark}\label{re: density zero}
    Given $f \in \Hi$, and $(f_K)_{K\in \N} \subseteq \Hi$ with $\sup_{K \in \N} \norminf{f_K} < \infty$, the condition $\normB{f-f_K}1\to0$ means
exactly that the upper density of $$E_{K,\varepsilon}:=\{t \in \R :\ |f(it)-f_K(it)|>\varepsilon\}$$ tends to $0$ as $K \to \infty$, for each
$\varepsilon>0$. Recall that the \emph{upper density} of a set $E \subseteq \R$ is defined by
$$\overline{d}(E):= \limsup_{T \to \infty} \frac{1}{2T} \int_{-T}^T \chi_{E}(t) \, dt.$$
\end{remark}

\begin{lemma}\label{lemma: domination criterion}
Let $f\in\Hi$. If for every $K\in \N$ there is a measurable $h_K\ge0$ on $\R$ with
$|f(it)|^2\le h_K(t)$ for a.e. $t \in \R$ and $\limsup_{T \to \infty} \frac1{2T}\int_{-T}^Th_K(t) \, dt\le\normd f^2+\varepsilon_K$,
where $\varepsilon_K\to0$, then $f\in\Car$.
\end{lemma}
\begin{proof}
   This is an immediate consequence of Proposition~\ref{prop:onesided}.
\end{proof}

The point of these lemmas is that one never has to compute $\lim_{T \to \infty} \Mt{f;2}$: by Proposition~\ref{prop:onesided} an upper bound suffices, and to get an upper bound one may approximate or dominate $|f(it)|$. Remark~\ref{re: density zero} says that we can approximate outside sets of small upper density by functions in the Carlson class.

On the other hand, if we can dominate $|f(it)|$ by something already known to satisfy the Carlson identity, Lemma~\ref{lemma: domination criterion} applies: if  $|f(it)|^2 \leq |g_K(it)|^2$, where $g_K\in\Car$ and
$\normd{g_K}\to\normd f$, then $f\in\Car$.

Similarly, domination outside sets of small upper density also suffices. For example, if for every $K \in \N$, we consider $E_K \subseteq \R$ with $$\lim_{K \to \infty} \overline{d}(E_K)= 0$$ and dominate $|f(it)| \leq |f_K(it)|$ for a.e. $t \notin E_K$, with $f_K \in \Car$, $\lim_{K \to \infty} \normd{f_K}= \normd f$, we have $f \in \Car$ taking $$h_K(t)=|f_K(it)|^2+\norminf{f}^2\chi_{E_K}(t) $$ and using Lemma~\ref{lemma: domination criterion}.

\subsection{$\Car$ as an algebra and stability properties}\label{subsec:algebra}

In this subsection we prove Theorem~\ref{thm:algebra nuevo}, and we collect some elementary
stability properties of $\Car$ in Proposition~\ref{prop:transl}. Most of the arguments rest on
the characterization \ref{char:v} of Proposition~\ref{prop:char}: $f\in\Car$ if and only if
$\normB{f-f_\sigma}1\to0$ as $\sigma\to0^+$.

We begin by checking that the functional calculus in Theorem~\ref{thm:algebra nuevo} does not
lead us out of $\Hi$. This is not completely obvious: if $F_1,\dots,F_k$ are the lifts of
$f_1,\dots,f_k\in\Hi$, the joint range of $(F_1,\dots,F_k)$ on $B_{c_0}$ may be larger than the
closure of the joint range of $(f_1,\dots,f_k)$ on $\Cp$ (for $f_1=2^{-s}$ and $f_2=3^{-s}$ the
former is $\D^2$, while the latter is contained in $\{|z_2|=|z_1|^{\log3/\log2}\}$), so that
$\Phi(F_1,\dots,F_k)$ need not be defined on $B_{c_0}$. We look instead at the functions near
$\Rea s=+\infty$.

\begin{lemma}\label{lem:Hinfty}
Let $f_1,\dots,f_k\in\Hi$, let $K$ be the closure of $\{(f_1(s),\dots,f_k(s)):\ s\in\Cp\}$, and
let $\Phi$ be holomorphic on a neighbourhood of $K$. Then $\Phi(f_1,\dots,f_k)\in\Hi$. 
\end{lemma}

Note that a particular case of the lemma gives the following known fact (see, for example, \cite[Theorem 1.4 (1)]{MQ}): if $f\in\Hi$ and $|f|\ge\delta>0$ on $\Cp$, then $1/f\in\Hi$. 

\begin{proof}
The function $g:=\Phi(f_1,\dots,f_k)$ is holomorphic on $\Cp$ and bounded by $\max_K|\Phi|$, so
by Bohr's theorem (in the form recalled in Section~\ref{sec:prelim}) it is enough to show that
$g$ is the sum of a convergent Dirichlet series on some half-plane. Write
$f_j=\sum_na^{(j)}_nn^{-s}$
and recall from \cite[Remark 1.20]{DGMS19} that 
\begin{equation}\label{eq-coef1}
   f_j(s)\to a^{(j)}_1 \text{ as }\Rea s\to\infty,  \ j=1,\dots,k.
\end{equation} This means that the point
$c=(a^{(1)}_1,\dots,a^{(k)}_1)$ belongs to $K$. Choose $\rho>0$ such that
$$\Phi(c+w)=\sum_{\alpha\in\N_0^k}\varphi_\alpha w^\alpha$$ whenever $\max_j|w_j|\le\rho$, with
$\sum_{\alpha\in\N_0^k}|\varphi_\alpha|\rho^{|\alpha|}<\infty$. Using \eqref{eq-coef1} again, we can choose $\sigma_0>1$ such that
$|f_j(s)-a_1^{(j)}|< \rho$ for every $j=1,\dots,k$ whenever  $\Rea s\ge\sigma_0$.
Hence, 
\[
g(s)=\sum_{\alpha\in\N_0^k}\varphi_\alpha\prod_{j=1}^k\Bigl(\sum_{n\ge2}a^{(j)}_nn^{-s}\Bigr)^{\alpha_j}
\]
and the sum can be rearranged as a Dirichlet series converging 
on $\Rea s\ge\sigma_0$, which completes the proof. 
\end{proof}

\begin{proof}[Proof of Theorem~\ref{thm:algebra nuevo}, first assertion]
Closedness is Lemma~\ref{lemma: approximation criterion}, and the Dirichlet polynomials
belong to $\Car$ by Proposition~\ref{prop:carlson}. For the algebra property, first note that
$|f(it)n^{-it}|=|f(it)|$ and $\normd{fn^{-s}}=\normd f$, so $\Car$ is stable under
multiplication by $n^{-s}$; it is clearly stable under multiplication by scalars. If $f,g\in\Car$ and $S_N,T_N$ are their partial sums, then by
Proposition~\ref{prop:char}\ref{char:iii}
\[\normB{(f+g)-(S_N+T_N)}2\le\normB {f-S_N}2+\normB {g-T_N}2 \xrightarrow[N \to \infty]{}0,\]
and Lemma~\ref{lemma: approximation criterion} with $f_N:= S_N +T_N$ gives $f+g\in\Car$. For the product write
\[fg=fT_N+f(g-T_N).\] The first term is a linear combination of the $fn^{-s}$, hence in $\Car$. For
the second, since $g-T_N\in\Car$ by Proposition~\ref{prop:char}\ref{char:ii}, \[\normB{f(g-T_N)}2 \le \norminf f\normB{g-T_N} 2 = \norminf f\normd{g-T_N}\xrightarrow[N \to \infty]{}0,\]
and also $\normd{f(g-T_N)}\le\norminf f\normd{g-T_N}\to0$. So $fT_N\to fg$ in $B^2$ with convergent $\Hd$-norms, and
Lemma~\ref{lemma: approximation criterion} applies. Thus $\Car$ is a closed subalgebra of $\Hi$.

For the functional calculus, let $f_1,\dots,f_k\in\Car$, let $K$ be the closure of their
joint range on $\Cp$ and let $\Phi$ be holomorphic on an open set $U\supset K$. By
Lemma~\ref{lem:Hinfty}, $h:=\Phi(f_1,\dots,f_k)\in\Hi$. The function $\Phi$ is Lipschitz on
$K$ (it is the restriction of a locally Lipschitz function to a compact set), so let $L$ be the Lipschitz constant.
For a.e.\ $t \in \R$ the radial limits $f_j(it)$ in \eqref{eq:fatou} exist and $(f_1(it),\dots,f_k(it))\in K$, so
$h(it)=\Phi(f_1(it),\dots,f_k(it))$ by continuity of $\Phi$; also
$h_\sigma=\Phi((f_1)_\sigma,\dots,(f_k)_\sigma)$. Therefore
\[
\normB{h-h_\sigma}1\le L\sum_{j\le k}\normB{f_j-(f_j)_\sigma}1\,,
\]
and Proposition~\ref{prop:char}\ref{char:v}, applied first to each $f_j$ and then to $h$, gives $h\in\Car$.
\end{proof}

For part \ref{alg:a} we need to know that an element of $\Hi$ which is not identically zero is
rarely small on the imaginary axis. Recall that
$$\ud(E)=\limsup_{T\to\infty}\frac1{2T}|E\cap[-T,T]|$$ denotes the upper density of a measurable set
$E\subset\R$.

\begin{lemma}\label{lem:notzero}
If $f\in\Hi$ and $f\not\equiv0$, then $\ud\{t\in\R:\ |f(it)|<\eta\}\to0$ as $\eta\to0^+$.
\end{lemma}

\begin{proof}
By \cite[Corollary~3.7]{BKP25}, $$C:=\sup_{\tau\in\R}\int_\tau^{\tau+1}\bigl|\log|f(it)|\bigr|\,dt<\infty.$$
Let $0<\eta<1$ and $E_\eta=\{t \in \R:\ |f(it)|<\eta\}$. Since $|\log|f(it)||>\log(1/\eta)$ on $E_\eta$,
Chebyshev's inequality gives $|E_\eta\cap[\tau,\tau+1]|\le C/\log(1/\eta)$ for every $\tau\in\R$.
Covering $[-T,T]$ by $\lceil2T\rceil$ intervals of length one, we get
$|E_\eta\cap[-T,T]|\le\lceil2T\rceil\,C/\log(1/\eta)$, hence $\ud(E_\eta)\le C/\log(1/\eta)$, which
tends to $0$ as $\eta\to0^+$.
\end{proof}

\begin{proof}[Proof of Theorem~\ref{thm:algebra nuevo}\ref{alg:a}]
If $g\in\Car$, then $fg\in\Car$ by the first assertion of the theorem. Conversely, assume that
$fg\in\Car$. Since $(fg)_\sigma=f_\sigma g_\sigma$, for almost every $t \in \R$ we have
\[
f(it)\bigl(g(it)-g_\sigma(it)\bigr)=\bigl((fg)(it)-(fg)_\sigma(it)\bigr)-\bigl(f(it)-f_\sigma(it)\bigr)g_\sigma(it),
\]
so that, by \eqref{eq:besic} and Proposition~\ref{prop:char}\ref{char:v} applied to $fg$ and to $f$,
\[
\normB{f(g-g_\sigma)}1\le\normB{fg-(fg)_\sigma}1+\norminf g\,\normB{f-f_\sigma}1\xrightarrow[\sigma\to0^+]{}0 .
\]
Fix $\eta>0$ and let $E_\eta=\{t:\ |f(it)|<\eta\}$. Since $|g(it)-g_\sigma(it)|\le2\norminf g$, we
have
\[
|g(it)-g_\sigma(it)|\le\frac1\eta\,|f(it)|\,|g(it)-g_\sigma(it)|+2\norminf g\,\mathbf 1_{E_\eta}(t)
\qquad\text{for a.e. } t\in\R,
\]
and hence $$\limsup_{\sigma\to0^+}\normB{g-g_\sigma}1\le2\norminf g\,\ud(E_\eta).$$ By
Lemma~\ref{lem:notzero}, the right-hand side tends to $0$ as $\eta\to0^+$, and
Proposition~\ref{prop:char}\ref{char:v} gives $g\in\Car$.
\end{proof}

We now turn to part \ref{alg:b}. We use two classical facts of one-variable analysis: a bounded
holomorphic function $g$ on $\Cp$ is the Poisson integral of its boundary values,
\begin{equation}\label{eq:poisson}
g(a+it)=\int_\R P_a(y)\,g(i(t-y))\,dy,\qquad P_a(y)=\frac{a}{\pi(a^2+y^2)}\,,
\end{equation}
and the weak type $(1,1)$ inequality for the centred Hardy--Littlewood maximal operator
$$\mathcal M\psi(t)=\sup_{r>0}\frac1{2r}\int_{t-r}^{t+r}|\psi|$$ on $\R$, namely
$$|\{t \in \R: \mathcal M\psi(t)>\lambda\}|\le\frac3\lambda\lVert\psi\rVert_{L^1(\R)}$$ (see \cite[Chapter~2]{Grafakos}).
The next lemma is a maximal version of the implication $f\in\Car\Rightarrow\normB{f-f_\sigma}1\to0$
of Proposition~\ref{prop:char}: not only is $f(\sigma+it)$ close to $f(it)$ for most $t$, but so
is the whole segment $f(a+it)$, $0<a\le\sigma$.

\begin{lemma}\label{lem:maximal}
Let $f\in\Car$ and $\eta>0$. For $\sigma>0$ put
\[
E_\sigma:=\Big\{t\in\R:\ f(it)\ \text{exists and}\ \sup_{0<a\le\sigma}|f(a+it)-f(it)|\ge\eta\Big\}.
\]
Then $E_\sigma$ is measurable and $\lim_{\sigma\to0^+}\ud(E_\sigma)=0$.
\end{lemma}

\begin{proof}
Since $a\mapsto f(a+it)$ is continuous, the supremum in the definition of $E_\sigma$ may be
taken over $a\in(0,\sigma]\cap(\Q\cup\{\sigma\})$. Each function $t\mapsto f(a+it)$ is
continuous, the set of $t$ at which the limit $f(it)$ in \eqref{eq:fatou} exists is a Borel set (by the Cauchy
criterion along rational values of $a$), and $t\mapsto f(it)$ is measurable on it. So
$E_\sigma$ is measurable.

Write $f=\sum_{n \in \N}b_nn^{-s}$ and fix $\varepsilon>0$. There is $N\in\N$ such that the partial sum
$S=\sum_{n\le N}b_nn^{-s}$ satisfies $\normd{f-S}\le\varepsilon$. Put $g:=f-S$ and
$\varphi(x):=|g(ix)|$, defined for almost every $x$. By Proposition~\ref{prop:char}\ref{char:ii},
$g\in\Car$, and hence, by \eqref{eq:besic},
\begin{equation}\label{eq: lemmax1}
\normB g1\le\normB g2=\normd{g}\le\varepsilon .
\end{equation}
On the one hand, since $|n^{-a}-1|\le a\log n$ for $a>0$, we have
\begin{equation}\label{eq: lemmax2}
|S(a+it)-S(it)|\le aC_S\qquad(a>0,\ t\in\R),
\end{equation}
where $C_S:=\sum_{n\le N}|b_n|\log n$. On the other hand, fix $T>0$ and put
$$\psi_T:=\varphi\mathbf 1_{[-T-1,T+1]}.$$ Let $t\in[-T,T]$ and $a>0$. If $|y|\le1$, then
$t-y\in[-T-1,T+1]$, so $\varphi(t-y)=\psi_T(t-y)$. Applying \eqref{eq:poisson} to $g$ and
splitting the integral at $|y|=1$, we get
\[
|g(a+it)|\le\int_\R P_a(y)\,\psi_T(t-y)\,dy+\norminf{g}\int_{|y|>1}P_a(y)\,dy .
\]
The second integral equals $\frac2\pi\arctan a\le a$. Since $P_a$ is even, non-increasing in
$|y|$ and $\int_\R P_a=1$, the first term is at most $\mathcal M\psi_T(t)$ (see
\cite[Theorem~2.1.10]{Grafakos}). Therefore
\begin{equation}\label{eq: lemmax3}
|g(a+it)|\le\mathcal M\psi_T(t)+\norminf{g}\,a\qquad(a>0,\ t\in[-T,T]).
\end{equation}
For $\lambda>0$ the weak type $(1,1)$ inequality gives
\begin{equation}\label{eq: lemmax4}
\frac1{2T}\big|\{t\in[-T,T]:\ \mathcal M\psi_T(t)>\lambda\}\big|
\le\frac3\lambda\cdot\frac1{2T}\int_{-T-1}^{T+1}\varphi
=\frac3\lambda\cdot\frac{T+1}{T}\,\Mt[T+1]{g;1}\,,
\end{equation}
while Chebyshev's inequality and \eqref{eq: lemmax1} give
\begin{equation}\label{eq: lemmax5}
\ud\{\varphi\ge\lambda\}\le\varepsilon/\lambda .
\end{equation}

Let $\sigma_0>0$ satisfy $\sigma_0(C_S+\norminf{g})\le\eta/3$, and let $\sigma\le\sigma_0$ and
$T>0$. If $t\in[-T,T]$ and $f(it)$ exists, then $g(it)$ exists and $|g(it)|=\varphi(t)$, so
for $0<a\le\sigma$, by \eqref{eq: lemmax2} and \eqref{eq: lemmax3},
\[
|f(a+it)-f(it)|\le|S(a+it)-S(it)|+|g(a+it)|+|g(it)|
\le\frac\eta3+\mathcal M\psi_T(t)+\varphi(t)\,.
\]
Hence every $t\in E_\sigma\cap[-T,T]$ satisfies $\mathcal M\psi_T(t)+\varphi(t)\ge2\eta/3$,
so that $\mathcal M\psi_T(t)>\eta/4$ or $\varphi(t)\ge\eta/3$. By \eqref{eq: lemmax4},
\[
\frac{|E_\sigma\cap[-T,T]|}{2T}\le\frac{12}\eta\cdot\frac{T+1}{T}\,\Mt[T+1]{g;1}
+\frac{|\{\varphi\ge\eta/3\}\cap[-T,T]|}{2T}\,.
\]
Taking $\limsup_{T\to\infty}$ and using \eqref{eq: lemmax1} and \eqref{eq: lemmax5}, we obtain
$\ud(E_\sigma)\le12\varepsilon/\eta+3\varepsilon/\eta=15\varepsilon/\eta$ for all
$\sigma\le\sigma_0$. Hence $\limsup_{\sigma\to0^+}\ud(E_\sigma)\le15\varepsilon/\eta$, and
$\varepsilon>0$ was arbitrary.
\end{proof}

The following lemma is the only place where we use that  $\Phi$ is not constant. We write
$\D_R=\{|z|<R\}$, $\overline \D_M=\{|z|\le M\}$.

\begin{lemma}\label{lem:light}
Let $\Phi$ be holomorphic and non-constant on $\D_R$ and $0<M<R$. For every
$\rho>0$ there is $\eta>0$ such that every connected set
$C\subset\overline{\mathbb{D}}_M$ with $\operatorname{diam}\Phi(C)\le\eta$ satisfies
$\operatorname{diam}C<\rho$.
\end{lemma}

\begin{proof}
The restriction of $\Phi$ to the compact set $\overline{\D}_M$ is light \cite[Chapter~VI, (4.1)]{Whyburn58}, and the statement follows
immediately from \cite[Chapter~VII, (4.41)]{Whyburn42}, applied to the compact and connected set $X=\Phi(\overline{C})$.
\end{proof}

\begin{proof}[Proof of Theorem~\ref{thm:algebra nuevo}\ref{alg:b}]
We put $M=\norminf f$. If $f\in\Car$, then $\Phi\circ f\in\Car$ by the first assertion of the theorem, since the
closure of the range of $f$ is contained in $\overline \D_M$. Conversely, let
$h:=\Phi\circ f\in\Car$ and fix $\rho>0$. We may assume $M>0$. Let $\eta>0$ be given by Lemma~\ref{lem:light} for $\Phi$, $M$ and $\rho$, and let $E_\sigma$ be the sets of Lemma~\ref{lem:maximal} for $h$ and $\eta/2$. Let $\Lambda$ be the set of $t\in\R$ at which
both limits $f(it)=\lim_{a\to0^+}f(a+it)$ and $h(it)=\lim_{a\to0^+}h(a+it)$ exist; its
complement is a null set. For $t\in\Lambda$ we have $|f(it)|\le M$ and, by continuity of $\Phi$,
\begin{equation}\label{eq:fibre}
h(it)=\Phi\bigl(f(it)\bigr)\qquad(t\in\Lambda).
\end{equation}
Fix $\sigma>0$ and $t\in\Lambda\setminus E_\sigma$, and define $\gamma\colon[0,1]\to\overline \D_M$
by $\gamma(0):=f(it)$ and $\gamma(x):=f(x\sigma+it)$ for $0<x\le1$. It is continuous on $(0,1]$
because $f$ is holomorphic, and at $0$ because $t\in\Lambda$. By \eqref{eq:fibre} and since $t\notin E_\sigma$,
\[
|\Phi(\gamma(x))-\Phi(\gamma(0))|=|h(x\sigma+it)-h(it)|<\eta/2\qquad(0<x\le1),
\]
so $\operatorname{diam}\Phi(\gamma([0,1]))\le\eta$. Since $\gamma([0,1])\subset\overline\D_M$
is connected, Lemma~\ref{lem:light} gives
$$|f(\sigma+it)-f(it)|=|\gamma(1)-\gamma(0)|\le\operatorname{diam}\gamma([0,1])<\rho.$$ Hence
$$|f(it)-f_\sigma(it)|\le\rho+2M\,\mathbf 1_{E_\sigma}(t)$$ for almost every $t$, and averaging
over $[-T,T]$ and taking $\limsup_{T\to\infty}$ we get
\[
\normB{f-f_\sigma}1\le\rho+2M\,\ud(E_\sigma)\qquad(\sigma>0).
\]
By Lemma~\ref{lem:maximal}, $\limsup_{\sigma\to0^+}\normB{f-f_\sigma}1\le\rho$. Since
$\rho>0$ was arbitrary, $\normB{f-f_\sigma}1\to0$, and $f\in\Car$ by
Proposition~\ref{prop:char}\ref{char:v}.
\end{proof}

For $\Phi(z)=z^k$, part \ref{alg:b} is elementary: since $|f^k|^2=|f|^{2k}$ and
$\normd{f^k}^2=\normp f{2k}^{2k}$, we have $f^k\in\Car$ if and only if
$\lim_T\Mt{f;2k}=\normp f{2k}^{2k}$, which is equivalent to $f\in\Car$ by
Proposition~\ref{prop:otherexponents}.

We finish this section with some further stability properties.

\begin{proposition}\label{prop:transl}
Let $f\in\Hi$.
\begin{enumerate}[(a)]
\item If $f\in\Car$ and $\tau\in\R$, then $f(\cdot+i\tau)\in\Car$.
\item For every integer $d\ge1$, $f(d\,\cdot)=\sum_na_n(n^d)^{-s}$ belongs to $\Car$ if and
only if $f$ does.
\item $f_\sigma\in\Car$ for every $\sigma>0$. Hence, every element of $\Hi$ is a bounded
pointwise limit of elements of $\Car$, so $\Car$ is closed in norm but not weak-$*$ closed.
\end{enumerate}
\end{proposition}

\begin{proof}
(a) The function $f(\cdot+i\tau)$ has coefficients $a_nn^{-i\tau}$, so it has the same $\Hd$-norm
as $f$, and its boundary values are $f(i(t+\tau))$. Hence its mean $\Mt{f(\cdot+i\tau);2}$ is the
mean of $|f(iu)|^2$ over $[-T+\tau,T+\tau]$, which differs from $\Mt{f;2}$ by at most
$|\tau|\norminf f^2/T$.

(b) The function $f(d\,\cdot)$ belongs to $\Hi$, has the same $\Hd$-norm as $f$, and its
boundary values are $f(idt)$. Therefore $\Mt{f(d\,\cdot);2}=\Mt[dT]{f;2}$, and the two limits
exist simultaneously and coincide.

(c) The first assertion is part of Proposition~\ref{prop:carlson}. The translates $f_\sigma$
are bounded by $\norminf f$ and converge to $f$ pointwise on $\Cp$ as $\sigma\to0^+$. They also
converge to $f$ in the weak-$*$ topology of $\Hi$, identified through \eqref{eq:bohr-lift} with
the weak-$*$ closed subspace $H^\infty(\T^\infty)$ of $L^\infty(\T^\infty)$: on bounded sets,
weak-$*$ convergence amounts to the convergence of each Fourier coefficient, and the
coefficients of $f_\sigma$ are $a_nn^{-\sigma}$. Since $\Car\ne\Hi$ by the examples of Saksman and Seip, $\Car$ is not
closed for these convergences.
\end{proof}

Vertical translations correspond to the characters $\chi_\tau=(p^{-i\tau})_p$ of the Bohr
group $\T^\infty$, which form a dense subgroup. As we shall see in
Section~\ref{sec:complement}, $\Car$ is \emph{not} invariant under all characters.

\subsection{Multiplicative coefficients}
We now prove Proposition \ref{prop-multcoef}, that is, that Dirichlet series with multiplicative coefficients belong to $\Car$.

\begin{proof}[Proof of Proposition \ref{prop-multcoef}]
Let $f\in\Hi$ have multiplicative coefficients. If $a_1=0$, then $f=0$, so we may assume
$a_1=1$. For each $j \in \N$ let $f_j=P_{\{p_j\}}f$, that is, $$f_j(s)=1+\sum_{k\in \N}a_{p_j^k}p_j^{-ks}.$$
By Remark~\ref{rem-proy-primos}, $f_j\in\Hi$, and clearly $\norminf{f_j}\ge|a_1|=1$. By
multiplicativity, the lift of $P_{\le N}f$ is the product of the lifts of $f_1,\dots,f_N$, which
depend on different variables. Hence
\[
P_{\le N}f=\prod_{j\le N}f_j\qquad\text{and}\qquad
\prod_{j\le N}\norminf{f_j}=\norminf{P_{\le N}f}\le\norminf f
\]
for every $N \in \N$. Thus the product $\prod_{j \in \N} \norminf{f_j}$ converges, and
$L_N:=\prod_{j>N}\norminf{f_j}$ tends to $1$ as $N\to\infty$.

Fix $N$. For $M>N$ we have $P_{\le M}f=P_{\le N}f\cdot\prod_{N<j\le M}f_j$, so that
$|P_{\le M}f|\le L_N|P_{\le N}f|$ on $\Cp$. The functions $P_{\le M}f$ converge to $f$ on
$\Rea s>1/2$ (where $f$ converges absolutely) and are bounded by $\norminf f$, hence they
converge to $f$ pointwise on $\Cp$ by Vitali's theorem. Therefore $|f|\le L_N|P_{\le N}f|$ on
$\Cp$ and, taking boundary values, $|f(it)|\le L_N|P_{\le N}f(it)|$ for almost every $t$. Now,
$P_{\le N}f$ is a finite product of functions which depend on a single prime each. These functions belong to 
$\Car$ (see  Proposition~\ref{prop:elementary}\ref{el:c} below for an  elementary proof)  and, by Theorem~\ref{thm:algebra nuevo}, so does $P_{\le N}f$.
Since $P_{\le N}$ is a contraction of $\Hd$, we get
\[
\limsup_{T\to\infty}\Mt{f;2}\le L_N^2\lim_{T\to\infty}\Mt{P_{\le N}f;2}
=L_N^2\normd{P_{\le N}f}^2\le L_N^2\normd f^2 .
\]
Letting $N\to\infty$ we obtain $\limsup_{T \to \infty}\Mt{f;2}\le\normd f^2$, which implies that $f\in\Car$ by
Proposition~\ref{prop:onesided}.
\end{proof}

Something more can be said. If $q_1,q_2,\dots$ are distinct primes, $\psi_k\in H^\infty(\D)$
with $\lVert\psi_k\rVert_\infty\le1$, and the partial products $\prod_{k\le K}\psi_k(q_k^{-s})$
converge pointwise on $\Cp$ to some $f\not\equiv0$, then $f\in\Hi$,
$\normd f^2=\prod_k\lVert\psi_k\rVert_{H^2}^2$ and $f\in\Car$. The domination argument is the
same, but one also has to show that the partial products converge in $\Hd$ and that their
limit is a Dirichlet series, which makes the proof noticeably longer. We have preferred the
cleaner statement and proof above.

\section{Carlson sets}\label{sec:sets}

This section is devoted to Theorem~\ref{thm:sets}. Recall that $\Hi(A)$ denotes the set of $f\in\Hi$ supported in $A$, and $\langle S\rangle$ the multiplicative semigroup generated by a set $S$ of primes. Also, $A\subset\N$ is a Carlson set
if $\Hi(A)\subset\Car$. Subsets of Carlson sets are Carlson sets, and so are the translates
$nA$, $n\in\N$: if $f\in\Hi(nA)$, then $f=n^{-s}g$ with $g\in\Hi(A)$ (by the maximum
principle applied on the lifts, $\norminf g=\norminf f$), and $|f(it)|=|g(it)|$,
$\normd f=\normd g$. If $A_1,\dots,A_r$ are Carlson sets involving pairwise disjoint sets of
primes $S_j$ (that is, $A_j\subset\langle S_j\rangle$), then $A_1\cup\dots\cup A_r$ is a Carlson
set, because $f\in\Hi(\bigcup_jA_j)$ splits as $f=\sum_jP_{S_j}f-(r-1)a_1$ with
$P_{S_j}f\in\Hi(A_j\cup\{1\})$, and $\Car$ is a subspace containing the constants. Since $\N$
is not a Carlson set, countable unions are a different matter; they are the subject of
Theorem~\ref{thm:sets}\ref{sets:b}.

Recall that $\Au$ stands for the closure of the Dirichlet polynomials in $\Hi$. By a theorem of
Aron, Bayart, Gauthier, Maestre and Nestoridis \cite{ABGMN}, $\Au$ consists exactly of the
Dirichlet series that converge on $\Cp$ and are uniformly continuous there. Since $\Car$ is
closed, we have $\Au\subset \Car$. Therefore, any $A$ with $\Hi(A)\subset \Au$ is a Carlson set.
This is the case in the following two examples.
\begin{itemize}
\item If $\{\log n:\ n\in A\}$ is linearly independent over $\Q$, then $A$ is a Carlson set.
Indeed, the exponent vectors of the elements of $A$ are linearly independent, so at most $N$
of them involve only the first $N$ primes, and $P_{\le N}f$ is a Dirichlet polynomial for
$f\in\Hi(A)$. By Kronecker's theorem its norm is the sum of the moduli of its coefficients, and
since $P_{\le N}$ is a contraction we get $\sum_n|a_n|\le\norminf f$. Hence the series of $f$
converges uniformly on $\Rea s\ge0$, and $f\in\Au$.
\item $\{n:\ \Omega(n)\le d\}$ is a Carlson set for every $d$. Here we use the following fact:
every continuous $k$-homogeneous polynomial $P$ on $c_0$ is \emph{approximable}, that is, a uniform
limit on the unit ball of finite sums of products of elements of $\ell_1=c_0^*$ (see
\cite[Chapter~1]{dineen2012complex}). If $\pi_N$ denotes the projection of $c_0$ onto the
first $N$ coordinates, this gives
\begin{equation}\label{eq:approximable}
\lim_{N\to\infty}\sup_{\lVert z\rVert_\infty<1}|P(z)-P(\pi_Nz)|=0 ,
\end{equation}
because this is clear for finite sums of products of functionals ($\varphi\circ\pi_N\to\varphi$
in $\ell_1$) and $\sup_{\lVert z\rVert<1}|Q(\pi_Nz)|\le\sup_{\lVert z\rVert<1}|Q(z)|$. Now, the
lift of $f\in\Hi(\{\Omega\le d\})$ is a polynomial $\sum_{k\le d}P_k$ of degree at most $d$ on
$c_0$, and the lift of $P_{\le N}f$, which is a Dirichlet polynomial, is
$\sum_{k\le d}P_k\circ\pi_N$. By \eqref{eq:approximable}, $\norminf{f-P_{\le N}f}\to0$, so
$f\in\Au$.
\end{itemize}

The next examples do not rely on containment in $\Au$.

\begin{proposition}\label{prop:elementary}
Each of the following is a Carlson set:
\begin{enumerate}[(a)]
\item\label{el:c} $\{m^k:\ k\ge0\}$ for every integer $m\ge2$; 
\item\label{el:d} any \emph{lacunary} set $A=\{n_1<n_2<\cdots\}$ with $n_{k+1}/n_k\ge1+\delta$ for some
$\delta>0$. 
\end{enumerate}
\end{proposition}

\begin{proof}
\ref{el:c} Let $f\in\mathcal H_\infty(\{m^k\})$ and write $f(s)=\sum_{k\ge0}c_km^{-ks}$. The series
converges at every point of $\Cp$, and $s\mapsto m^{-s}$ maps $\Cp$ onto
$\D\setminus\{0\}$, so the power series $g(z)=\sum_{k\ge0}c_kz^k$ converges at every point
of $\D\setminus\{0\}$. Hence $g$ is holomorphic on $\D$, $f(s)=g(m^{-s})$ for
$s\in\Cp$, and $|g|\le\|f\|_\infty$ on $\D$. Let $g^*$ be the radial boundary
function of $g$, which exists a.e.\ on $\T$. Since $t\mapsto m^{-it}$ pulls back null sets
of $\T$ to null sets of $\R$, for almost every $t \in \R$ we have
$f(\sigma+it)=g(m^{-\sigma}m^{-it})\to g^*(m^{-it})$ as $\sigma\to0^+$. That is,
$f(it)=g^*(m^{-it})$ for almost every $t$. The function $t\mapsto g^*(m^{-it})$ is bounded by
$\|f\|_\infty$ and periodic, with period $2\pi/\log m$, and the mean of a bounded periodic
function over $[-T,T]$ tends to its mean over a period. Therefore
\[
  \lim_{T\to\infty}M_T(f;2)=\int_{\T}|g^*|^2\,dm=\sum_{k\ge0}|c_k|^2=\|f\|_{\mathcal H_2}^2\,.
\]

\ref{el:d} Write $f=\sum_{k \in \N}a_kn_k^{-s}$ and $\lambda_k=\log n_k$, so that
$\lambda_{k+1}-\lambda_k\ge\log(1+\delta)$. Since $$n_k\ge(1+\delta)^{k-1}n_1$$ and
$\sum_{k \in \N}|a_k|^2<\infty$, the Cauchy--Schwarz inequality shows that the series of $f$ converges
absolutely on every line $\Rea s=\sigma>0$. Fix $\sigma>0$ and put $x_k=a_kn_k^{-\sigma}$.
Expanding the square,
\[
\Mt{f_\sigma;2}=\sum_k|x_k|^2+\frac1T\sum_{j\ne k}x_j\overline{x_k}\,
\frac{\sin T(\lambda_k-\lambda_j)}{\lambda_k-\lambda_j}\,.
\]
Writing $\sin T(\lambda_k-\lambda_j)=\frac1{2i}\bigl(e^{iT\lambda_k}e^{-iT\lambda_j}-e^{-iT\lambda_k}e^{iT\lambda_j}\bigr)$
and applying the Montgomery--Vaughan inequality \cite{MV},
$$\bigl|\sum_{j\ne k}u_j\overline{u_k}/(\lambda_k-\lambda_j)\bigr|\le\pi\sum_k|u_k|^2/\log(1+\delta),$$
to $u_j=x_je^{-iT\lambda_j}$ and to $u_j=x_je^{iT\lambda_j}$ (first for finite sums, and then
by absolute convergence), we get
\[
\Mt{f_\sigma;2}\le\Bigl(1+\frac{\pi}{T\log(1+\delta)}\Bigr)\sum_k|x_k|^2
\le\Bigl(1+\frac{\pi}{T\log(1+\delta)}\Bigr)\normd f^2 .
\]
Letting $\sigma\to0^+$, by dominated convergence on $[-T,T]$, we obtain 
\[
\Mt{f;2}\le\normd f^2\Bigl(1+\frac{\pi}{T\log(1+\delta)}\Bigr).
\]
Hence $\limsup_{T \to \infty} \Mt{f;2}\le\normd f^2$, and $f\in\Car$ by
Proposition~\ref{prop:onesided}.
\end{proof}

We now turn to Theorem~\ref{thm:sets}\ref{sets:a}. The case $d=0$ is
Proposition~\ref{prop:elementary}\ref{el:c}. In the general case, the idea is that the lift of
$f$ is, for each value of the variable of $q$, a polynomial of degree at most $d$ in the other
variables, and that bounded holomorphic functions with values in the space of such polynomials
have boundary values in norm.

\begin{proof}[Proof of Theorem~\ref{thm:sets}\ref{sets:a}]

Fix a prime $q$ and $d \in \N$, and let $f\in\Hi$ be supported in $$\{q^am:\ a \geq 0, \ \gcd(m,q)=1,\ \Omega(m)\le d\}.$$
Let $r_1<r_2<\cdots$ be the primes different from $q$, and write the lift of $f$ as $F(y,z)$,
where $y\in\D$ is the variable of $q$ and $z=(z_j)_j\in B_{c_0}$ collects the variables of the
$r_j$. Let $X$ be the space of continuous polynomials of degree at most $d$ on $c_0$, with the
norm $$\lVert P\rVert_X=\sup_{\lVert z\rVert_\infty<1}|P(z)|.$$ By the Cauchy inequalities, $X$ is
isomorphic to the direct sum of the spaces $\mathcal P(^kc_0)$ of $k$-homogeneous polynomials,
$k\le d$.

For each $y\in\D$, the function $F(y,\cdot)$ is bounded and holomorphic on $B_{c_0}$, and all
its monomials have degree at most $d$. Its Taylor series at $0$ converges to it on $B_{c_0}$,
and its homogeneous parts of degree larger than $d$ vanish (they vanish at the finitely supported
points, which are dense). So $G(y):=F(y,\cdot)$ belongs to $X$, with
$\lVert G(y)\rVert_X\le\norminf f$. Moreover $G$ is holomorphic: writing
$F(y,z)=\sum_{j\ge0}y^jF_j(z)$, the Cauchy inequalities give $F_j\in X$ with
$\lVert F_j\rVert_X\le\norminf f$, so $G(y)=\sum_jy^jF_j$ is a power series converging in $X$ on
$\D$.

Each $\mathcal P(^kc_0)$ is isometrically the dual of the symmetric projective tensor product
of $k$ copies of $c_0$ \cite[Chapter~1]{dineen2012complex}, and it is separable by
\eqref{eq:approximable}. Separable dual spaces have the Radon--Nikodym property
\cite[Chapter~III]{DU77}, and so do finite direct sums of them. Therefore every bounded
holomorphic function from $\D$ into $X$ has radial limits in norm at almost every point of
$\T$ \cite{BD82} (see also \cite[Chapter~23]{DGMS19}). In particular,
$G^*(w):=\lim_{r\to1^-}G(rw)$ exists in $X$ for almost every $w\in\T$, and
$\lVert G^*(w)\rVert_X\le\norminf f$. For $N\in\N$ put
\[
\psi_N(w):=\bigl\lVert G^*(w)-G^*(w)\circ\pi_N\bigr\rVert_X ,
\]
where $\pi_N$ is the projection onto the first $N$ coordinates, as in \eqref{eq:approximable}
(and $\psi_N(w)=0$ if $G^*(w)$ does not exist). The functions $\psi_N$ are measurable, because
$G^*$ is an almost everywhere limit of the continuous maps $w\mapsto G(r_nw)$, $r_n\to1^-$, and
$P\mapsto\lVert P-P\circ\pi_N\rVert_X$ is continuous on $X$. They are bounded
by $2\norminf f$, and $\psi_N\to0$ almost everywhere by \eqref{eq:approximable}, applied to each
homogeneous part of $G^*(w)$. Hence
$$\lim_{N \to \infty} \int_\T\psi_N\,dm=0.$$

Let $f_N$ be the projection of $f$ onto the monomials that use only $q$ and $r_1,\dots,r_N$,
whose lift is $F(y,\pi_Nz)$. Then $\norminf{f_N}\le\norminf f$ and $\normd{f_N}\to\normd f$.
Moreover, $$f_N=\sum_{m}g_m(q^{-s})\,m^{-s},$$ where the sum runs over the finitely many
$m\in\langle r_1,\dots,r_N\rangle$ with $\Omega(m)\le d$, and $g_m(y)$ is the coefficient of
$z^{\alpha(m)}$ in the polynomial $F(y,\pi_Nz)$ of finitely many variables, so that
$g_m\in H^\infty(\D)$. By Proposition~\ref{prop:elementary}\ref{el:c} and
Theorem~\ref{thm:algebra nuevo}, $f_N\in\Car$.

For $\sigma>0$ and $t\in\R$, put $y=q^{-\sigma-it}$ and $\zeta=(r_j^{-\sigma-it})_j\in B_{c_0}$.
Then
\[
|f(\sigma+it)-f_N(\sigma+it)|=\bigl|\bigl(G(y)-G(y)\circ\pi_N\bigr)(\zeta)\bigr|
\le\bigl\lVert G(y)-G(y)\circ\pi_N\bigr\rVert_X .
\]
As $\sigma\to0^+$, $y$ tends radially to $q^{-it}$. Since $t\mapsto q^{-it}$ pulls back null sets
of $\T$ to null sets of $\R$, for almost every $t$ the radial limit $G^*(q^{-it})$ exists and $f$
and $f_N$ have boundary values at $it$, and then
\[
|f(it)-f_N(it)|\le\psi_N(q^{-it}) .
\]
The right-hand side is a bounded periodic function of $t$, with period $2\pi/\log q$, so its
mean over $[-T,T]$ tends to $\int_\T\psi_N\,dm$. Therefore
$$\normB{f-f_N}1\le\int_\T\psi_N\,dm\xrightarrow[]{N\to +\infty}0,$$ and
Lemma~\ref{lemma: approximation criterion}\ref{approx:b} gives $f\in\Car$.
\end{proof}

\begin{remark}
The prime $q$ plays no special role in Theorem~\ref{thm:sets}\ref{sets:a}: what matters is that
there is a \emph{single} free prime. Two free primes fail even if all the other primes are
omitted, as the Saksman--Seip examples show (they involve only the primes $2$ and $3$).
\end{remark}

We now turn to Theorem~\ref{thm:sets}\ref{sets:b}. The main ingredient is a Sidon-type
inequality: blocks living on disjoint sets of variables cannot cancel each other.

\begin{proof}[Proof of Theorem~\ref{thm:sets}\ref{sets:b}]
Let $A=\bigcup_{k\ge1}A_k\cup\{q^a:\ a\ge0\}$, let $f\in\mathcal H_\infty(A)$ and $M:=\|f\|_\infty$.
The function $P_{\{q\}}f$ belongs to $\mathcal H_\infty(\{q^a:\ a\ge0\})$, so, as in the proof of
Proposition~\ref{prop:elementary}\ref{el:c}, $P_{\{q\}}f=\psi(q^{-s})$ with $\psi\in H^\infty(\mathbb D)$.
We split the rest of $f$ into blocks:
\[
  B_k:=P_{\{q\}\cup S_k}f-P_{\{q\}}f\qquad(k\ge1).
\]
We also put $T_K:=\{q\}\cup S_1\cup\dots\cup S_K$ and set $f_K:=P_{T_K}f$. Since the $S_k$ are
pairwise disjoint and every element of $A_k$ involves some prime of $S_k$, the elements of $A$
which use only primes of $\{q\}\cup S_k$ are those of $\{q^a:\ a\ge0\}\cup A_k$, and those which use
only primes of $T_K$ are those of $\{q^a:\ a\ge0\}\cup A_1\cup\dots\cup A_K$. Hence
$f_K=\psi(q^{-s})+\sum_{k=1}^KB_k$, each $B_k$ belongs to $\mathcal H_\infty(A_k)\subset\mathcal C$,
and no monomial of $B_k$ is a pure power of $q$. Moreover $\psi(q^{-s})\in\mathcal C$ by
Proposition~\ref{prop:elementary}\ref{el:c}, and therefore $f_K\in\mathcal C$. We also have
$\|f_K\|_\infty\le M$, and $\|f_K\|_{\mathcal H_2}\to\|f\|_{\mathcal H_2}$, because the coefficients
of $f_K$ are those of $f$ on $A\cap\langle T_K\rangle$. Finally, $f_K\to f$ pointwise on
$\operatorname{Re}s>1/2$, where the series of $f$ converges absolutely, and hence on $\mathbb C_+$
by Vitali's theorem. Thus $f(s)=\psi(q^{-s})+\sum_{k\ge1}B_k(s)$ for $s\in\mathbb C_+$.

For $k\ge1$ let $\widetilde B_k(y,z)$ be the lift of $B_k$, a bounded holomorphic function on
$\mathbb D\times\mathbb D^{S_k}$, where $y$ is the variable of $q$ (the lift of $\psi(q^{-s})$ is
$\psi(y)$), and put
\[
  \varphi_k(y):=\sup_{z\in\mathbb D^{S_k}}|\widetilde B_k(y,z)|\,.
\]
We claim that
\begin{equation}\label{eq:sidon}
  \sum_{k\ge1}\varphi_k(y)\le\pi M\qquad\text{for every } y\in\mathbb D.
\end{equation}
Fix $y\in\mathbb D$, $K\in\mathbb N$ and $0<\rho<1$, let $\varphi_k^\rho(y)$ be the maximum of
$|\widetilde B_k(y,\cdot)|$ on the torus $(\rho\T)^{S_k}$, and for $\theta\in\mathbb R$ let
\[
  h_k(\theta):=\max_{z\in(\rho\T)^{S_k}}\operatorname{Re}\bigl(e^{-i\theta}\widetilde B_k(y,z)\bigr),
\]
a continuous function of $\theta$. Since every monomial of $B_k$ contains a prime of $S_k$, the
mean of $\widetilde B_k(y,\cdot)$ over $(\rho\T)^{S_k}$ vanishes, and so $h_k\ge0$. If
$\widetilde B_k(y,\cdot)$ takes the value $\varphi_k^\rho(y)e^{i\psi_k}$ at some point of the torus,
then $h_k(\theta)\ge\varphi_k^\rho(y)\cos(\psi_k-\theta)$, and hence
$h_k(\theta)\ge\varphi_k^\rho(y)\cos^+(\psi_k-\theta)$, whose mean over $[0,2\pi]$ is
$\varphi_k^\rho(y)/\pi$. On the other hand, for each $\theta$ choose $z_k\in(\rho\T)^{S_k}$ at which
$h_k(\theta)$ is attained, $k\le K$. Since the $S_k$ are pairwise disjoint, $(y,z_1,\dots,z_K)$ is a
single point of the polydisc in the variables of $T_K$, and evaluating there the lift of
$f_K=\psi(q^{-s})+\sum_{k=1}^KB_k$, whose modulus is at most $M$, we get
\[
  \sum_{k=1}^Kh_k(\theta)=\operatorname{Re}\Bigl(e^{-i\theta}\sum_{k=1}^K\widetilde B_k(y,z_k)\Bigr)
  \le M-\operatorname{Re}\bigl(e^{-i\theta}\psi(y)\bigr)\,.
\]
Averaging over $\theta\in[0,2\pi]$, the last term disappears, and we obtain
\[
  \frac1\pi\sum_{k\le K}\varphi_k^\rho(y)\le M\,.
\]
By the maximum principle, $\varphi_k^\rho(y)$ increases to $\varphi_k(y)$ as $\rho\to1^-$, and
letting $\rho\to1^-$ and $K\to\infty$ we get \eqref{eq:sidon}.

For $s\in\mathbb C_+$ the point $\bigl(q^{-s},(p^{-s})_{p\in S_k}\bigr)$ lies in
$\mathbb D\times\mathbb D^{S_k}$, so $|B_k(s)|\le\varphi_k(q^{-s})$. Hence, with
$\Psi_K:=\sum_{k>K}\varphi_k$,
\begin{equation}\label{eq:majorant}
  |f(s)-f_K(s)|\le\Psi_K(q^{-s})\qquad(s\in\mathbb C_+).
\end{equation}
The majorant depends on $s$ only through $q^{-s}$, so along vertical lines it is periodic, with
period $\tau:=2\pi/\log q$. It remains to see that its mean is small, uniformly up to the boundary.
The family $\{\widetilde B_k(\cdot,z):\ z\in\mathbb D^{S_k}\}$ is uniformly bounded, hence
equicontinuous on compact subsets of $\mathbb D$, so $\varphi_k$ is continuous; being a supremum of
moduli of holomorphic functions, it is also subharmonic. Therefore its circle means
$M_k(r):=\int_\T\varphi_k(rw)\,dm(w)$ are non-decreasing in $r\in[0,1)$ (see e.g.\
\cite[Theorem~2.6.8]{Ransford95}). Let $M_k(1):=\lim_{r\to1^-}M_k(r)$. Integrating \eqref{eq:sidon}
over the circle of radius $r$ gives $\sum_{k\ge1}M_k(r)\le\pi M$ for every $r<1$, and by monotone
convergence $\sum_{k\ge1}M_k(1)\le\pi M$. Thus $\varepsilon_K:=\sum_{k>K}M_k(1)\to0$ as
$K\to\infty$, and
\[
  \int_\T\Psi_K(rw)\,dm(w)=\sum_{k>K}M_k(r)\le\varepsilon_K\qquad(0\le r<1).
\]
For fixed $\sigma>0$ the function $t\mapsto\Psi_K(q^{-\sigma}q^{-it})$ is periodic, with period
$\tau$, and bounded by $\pi M$. Hence, its mean over $[-T,T]$ differs from its mean over a period,
which is $\int_\T\Psi_K(q^{-\sigma}w)\,dm(w)\le\varepsilon_K$, by at most $\pi M\tau/T$,
independently of $\sigma$. Since $|f-f_K|\le2M$ on $\mathbb C_+$ and, by \eqref{eq:fatou},
$(f-f_K)(\sigma+it)\to(f-f_K)(it)$ for almost every $t$, dominated convergence and
\eqref{eq:majorant} give
\[
  \frac1{2T}\int_{-T}^T|f(it)-f_K(it)|\,dt
  =\lim_{\sigma\to0^+}\frac1{2T}\int_{-T}^T|(f-f_K)(\sigma+it)|\,dt
  \le\varepsilon_K+\frac{\pi M\tau}{T}\,,
\]
and therefore $\|f-f_K\|_{B^1}\le\varepsilon_K\to0$. Since $f_K\in\mathcal C$, $\|f_K\|_\infty\le M$
and $\|f_K\|_{\mathcal H_2}\to\|f\|_{\mathcal H_2}$,
Lemma~\ref{lemma: approximation criterion} \ref{approx:b} gives $f\in\mathcal C$.
\end{proof}

The hypothesis that the $A_k$ are Carlson sets is used only to know that $f_K\in\Car$, and it
cannot be dropped: with $q=2$, $S_1=\{3\}$ and $A_1=\{2^a3^b:\ b\ge1\}$ the set in the theorem
is $\langle2,3\rangle$, which is not a Carlson set. The disjointness of the $S_k$ is used to
realise the maximisers of all the blocks at one point. In the Saksman--Seip examples, the
natural blocks $g_j(z_1)z_2^{\,j}$ are powers of one and the same variable, and there the
Sidon-type bound fails: $\norminf{\sum_jg_jz_2^j}$ may be $1$ while $\sum_j\norminf{g_j}=\infty$.

\begin{corollary}\label{cor:blocksets}
\begin{enumerate}[(a)]
\item $\{q^am_j:\ a\ge0,\ j\ge1\}$ is a Carlson set for every prime $q$ and all pairwise
coprime integers $m_j$ prime to $q$. In particular, $\{2^kp_j^{\alpha_j}:\ k\ge0,\ j\ge2\}$ is
a Carlson set for any exponents $\alpha_j\ge1$.
\item If $S_1,S_2,\dots$ are pairwise disjoint finite sets of primes not containing $2$, then
$\bigcup_j\{2^am:\ m\in\langle S_j\rangle\setminus\{1\},\ \Omega(m)\le d_j\}$ is a
Carlson set for \emph{any} bounds $d_j$, including $d_j\to\infty$. In that case, if the sets
$S_j$ are non-empty, the set has unbounded $q$-free degree for every prime $q$, so it is not
covered by
Theorem~\ref{thm:sets}\ref{sets:a}.
\end{enumerate}
\end{corollary}

\begin{proof}
(a) We may assume $m_j>1$ for every $j$. Let $S_j$ be the set of primes dividing $m_j$, and
$A_j=m_j\{q^a:\ a\ge0\}$, a translate of a Carlson set by
Proposition~\ref{prop:elementary}\ref{el:c}. 

(b) Take
$A_j=\{2^am:\ m\in\langle S_j\rangle\setminus\{1\},\ \Omega(m)\le d_j\}$, which is a Carlson set
by Theorem~\ref{thm:sets}\ref{sets:a}. In both cases Theorem~\ref{thm:sets}\ref{sets:b}
applies.
\end{proof}

We end this section with the extension of Theorem \ref{thm:sets}\ref{sets:b} mentioned in the introduction.

\begin{proposition}\label{prop extension}
    {Let $q$ be a prime, $S_1,S_2,\dots$ pairwise disjoint finite sets of primes not
containing $q$, and $\psi\in H^\infty(\D)$. For each $k$, let $B_k\in\Car$ be supported in
$$\{q^am:\ a\ge0,\ m\in\langle S_k\rangle,\ m>1\}.$$ If
$\sup_K\bigl\lVert\sum_{k\le K}B_k\bigr\rVert_\infty<\infty$, then
$\psi(q^{-s})+\sum_kB_k\in\Car$.}
\end{proposition}

The proof is similar to that of
Theorem~\ref{thm:sets}\ref{sets:b}, and we only indicate the differences. Let
$f_K(s):=\psi(q^{-s})+\sum_{k\le K}B_k(s)$  and
$M':=\sup_K\norminf{f_K}<\infty$. The Sidon-type bound \eqref{eq:sidon} holds with $M'$ in place
of $M$, with the same proof: it only uses that $\norminf{f_K}\le M'$, that the sets $S_k$ are
pairwise disjoint, and that no monomial of $B_k$ is a power $q^a$, $a\ge0$. Hence
$\sum_{k \in \N}|B_k(s)|\le\pi M'$ on $\Cp$, the series $\sum_{k \in \N}B_k$ converges absolutely on $\Cp$, and,
by Vitali's theorem, the  sum $$f(s)=\psi(q^{-s})+\sum_kB_k(s)$$ is holomorphic on
$\Cp$, with $|f|\le M'$. To see that $f\in\Hi$, note that the supports of $\psi(q^{-s})$ and of the
$B_k$ are pairwise disjoint, so that the Dirichlet series $D$ whose coefficients are those of
$\psi(q^{-s})$ and of all the $B_k$ satisfies $\normd D^2=\lim_K\normd{f_K}^2\le (M')^2$; hence $D$
converges absolutely on $\Rea s>1/2$, where its sum is $f$, and Bohr's theorem gives $f=D\in\Hi$.
From this point on, the proof of Theorem~\ref{thm:sets}\ref{sets:b} applies word for word:
\eqref{eq:majorant} holds, the boundary majorant has small mean, $f_K\in\Car$,
$\norminf{f_K}\le M'$ and $\normd{f_K}\to\normd f$, so $f\in\Car$.

Note that Theorem~\ref{thm:sets}\ref{sets:b} is a particular case of
Proposition \ref{prop extension}
with the notation of its proof, take $\psi(q^{-s})=P_{\{q\}}f$ and
$B_k=P_{\{q\}\cup S_k}f-P_{\{q\}}f\in\Hi(A_k)\subset\Car$. The hypothesis $B_k\in\Car$ cannot
be weakened to $B_k\in\Hi$, since a bounded Dirichlet series involving finitely many primes need
not belong to $\Car$ (the Saksman--Seip examples involve two primes); it is satisfied, for
instance, when the $B_k$ are Dirichlet polynomials or have bounded $q$-free degree.

\smallskip
The results of this section do not give a complete characterisation of Carlson sets. We have some thoughts on what is missing, and would be happy to share them with interested readers.

\section{A chain of subalgebras}
\label{sec:complement}

In this section we prove Theorem~\ref{thm:picture}. Let us first check the inclusions. Every
monomial $n^{-s}$ belongs to $\Bq q$ for any prime $q$, since its $q$-free degree is
$\Omega(n)-v_q(n)$. Hence $G$ contains the Dirichlet polynomials and, being closed, $\Au\subset G$.
Trivially $G\subset G'$. By Theorems~\ref{thm:algebra nuevo} and \ref{thm:sets}\ref{sets:a} and
Proposition~\ref{prop:elementary}\ref{el:c}, the generators of $G'$ belong to the closed
subalgebra $\Car$, and so $G'\subset\Car$. Moreover, each map $f\mapsto f_\chi$ is an isometric
algebra automorphism of $\Hi$ which maps the set of generators of $G'$ onto itself, since it
preserves supports and $(\psi(m^{-\cdot}))_\chi=\psi(\chi(m)\,m^{-\cdot})$. Therefore $G'$ is
invariant under these maps, and $G'\subset\Cinv$. Clearly, $\Cinv\subset\Car$ (take
$\chi\equiv1$).

That the inclusions are strict will follow from the following facts.
\begin{enumerate}[(A)]
\item\label{pic:a} If $\psi\in H^\infty(\D)\setminus A(\D)$, then $\psi(2^{-s})\in G\setminus\Au$.
\item\label{pic:b}
If $\psi\in H^\infty(\D)\setminus A(\D)$ (for instance, a non-constant singular inner function),
then $\psi(6^{-s})\in G'\setminus G$.
\item \label{pic:c} There exists $f\in\Cinv\setminus G'$.
\item\label{pic:d} For every $f\in\Hi$ and Haar-almost every $\chi\in\T^\infty$,
$f_\chi\in\Car$.
\end{enumerate}
Indeed, \ref{pic:a}, \ref{pic:b} and \ref{pic:c} give the first three strict inclusions. If
$g\in\Hi\setminus\Car$ is one of the examples of Saksman and Seip, then,  by
\ref{pic:d}, there is $\chi$ with $g_\chi\in\Car$; since $(g_\chi)_{\bar\chi}=g\notin\Car$, we have
$g_\chi\in\Car\setminus\Cinv$ (where $\bar\chi=(\overline{\chi(p_k)})_{k \in \N}$ is the complex conjugate of $\chi$, that is, its inverse in $\T^\infty$).

Fact \ref{pic:d} is known: it is the case $p=2$ of \cite[Theorem~2.5]{BKP25} (see also
\cite[Lemma~2.4]{BKP25} and \cite[Corollary~3]{BK25}), it builds on work of Helson
\cite{Helson69}, and its proof rests on Birkhoff's ergodic theorem for the Kronecker flow.

\begin{proof}[Proof of \ref{pic:a}]
The function $\psi(2^{-s})$ has $2$-free degree $0$, so it lies in $\Bq2\subset G$. If
Dirichlet polynomials $Q_j$ converged uniformly to it, then the contraction $P_{\{2\}}$, which
fixes $\psi(2^{-s})$, would map them to Dirichlet polynomials $q_j(2^{-s})$ converging uniformly
to $\psi(2^{-s})$. So $q_j\to\psi$ uniformly on $\D$, and
$\psi$ would belong to $A(\D)$.
\end{proof}

\begin{proof}[Proof of \ref{pic:b}]
Clearly $\psi(6^{-s})\in G'$. For $f=\sum_{n \in \N} a_nn^{-s}\in\Hi$ put
\[
  Qf(s):=\sum_{k\ge0}a_{6^k}6^{-ks}.
\]
On lifts, $Q$ is the map $$F\mapsto\frac1{2\pi}\int_0^{2\pi}F(e^{i\theta}z_1,e^{-i\theta}z_2,0,0,\dots)\,d\theta,$$
since the monomial $z_1^az_2^b$ survives the integral only if $a=b$. So $Q$ is a contraction of
$\Hi$ with values in $\{h(6^{-s}):\ h\in H^\infty(\D)\}$, and $Q\psi(6^{-s})=\psi(6^{-s})$.

We claim that $Qf=h(6^{-s})$ with $h\in A(\D)$ for every $f\in G$. It is easy to check that 
$\norminf{h(6^{-s})}=\lVert h\rVert_{H^\infty(\D)}$. Since 
$A(\D)$ is closed and $Q$ is linear,
it suffices to prove the claim
for $f=u_1\cdots u_m$ with $u_j\in\Bq{q_j}$. Note that $Qf=Q(P_{\{2,3\}}f)$ and
$P_{\{2,3\}}f=P_{\{2,3\}}u_1\cdots P_{\{2,3\}}u_m$. If $u\in\Bq q$, then the exponent of $2$ (if
$q\ne2$) or of $3$ (if $q=2$) is bounded on the support of $u$, so $P_{\{2,3\}}u$ is a finite
sum of functions $a(2^{-s})\,b(3^{-s})$ with $a,b\in H^\infty(\D)$, and hence so is
$P_{\{2,3\}}f$. Finally, if $a(z)=\sum_k\alpha_kz^k$ and $b(z)=\sum_k\beta_kz^k$, then
\[
  Q\bigl(a(2^{-s})\,b(3^{-s})\bigr)=\sum_{k\ge0}\alpha_k\beta_k6^{-ks},
  \qquad\sum_{k\ge0}|\alpha_k\beta_k|\le\lVert a\rVert_{H^2}\lVert b\rVert_{H^2}<\infty,
\]
and a power series with summable coefficients belongs to $A(\D)$. This proves the claim.
Since $Q\psi(6^{-s})=\psi(6^{-s})$ and $\psi\notin A(\D)$, we get $\psi(6^{-s})\notin G$.
\end{proof}

For \ref{pic:c} we use the following operators. For $N\ge0$, $0<r<1$ and $z\in c_0$ put
$$T_{N,r}z:=(z_1,\dots,z_N,rz_{N+1},rz_{N+2},\dots).$$ Since
$\lVert T_{N,r}z\rVert_\infty\le\lVert z\rVert_\infty$, the map $F\mapsto F\circ T_{N,r}$ is a
contractive algebra homomorphism of $H^\infty(B_{c_0})$. Let $D_{N,r}$ be the corresponding
operator on $\Hi$: the lift of $D_{N,r}h$ is $H\circ T_{N,r}$ if $H$ is the lift of $h$. Thus
$D_{N,r}$ is an algebra homomorphism, $\norminf{D_{N,r}h}\le\norminf h$, and $D_{N,r}h=h$
whenever the lift of $h$ depends only on $z_1,\dots,z_N$.

\begin{lemma}\label{lem:propG'}
Every $h\in G'$ satisfies
\begin{equation}\label{eq:flat}
  \lim_{N\to\infty}\,\limsup_{r\to1^-}\norminf{h-D_{N,r}h}=0 .
\end{equation}
\end{lemma}

\begin{proof}
Let $\mathcal Z$ be the set of $h\in\Hi$ for which there is $N_0$ such that
$\norminf{h-D_{N,r}h}\to0$ as $r\to1^-$ for every $N\ge N_0$. We first check that
$\mathcal Z$ contains the generators of $G'$. The lift $\psi(z^{\alpha(m)})$ of a frequency
slice $\psi(m^{-s})$ depends only on $z_1,\dots,z_N$ as soon as $p_N$ is larger than every
prime dividing $m$, and then $D_{N,r}\psi(m^{-s})=\psi(m^{-s})$. Now let $h=\sum_na_nn^{-s}\in\Bq q$ have $q$-free degree at most $d$, let $H$ be its lift,
and let $N$ be such that $q\le p_N$. For $n\in\N$ let $k_N(n)$ be the number of prime factors
of $n$ larger than $p_N$, counted with multiplicity. For $n$ in the support of $h$, $k_N(n)$ is
at most the $q$-free degree of $n$, hence at most $d$. Let $z\in B_{c_0}$ have finitely many
non-zero coordinates, and for $|\lambda|<1/\lVert z\rVert_\infty$ let $T_{N,\lambda}z$ be
defined as $T_{N,r}z$ with $\lambda$ in place of $r$. Since $H$ restricted to finitely many variables is given by its
absolutely convergent monomial expansion,
\[
  P_z(\lambda):=H(T_{N,\lambda}z)=\sum_na_n\lambda^{k_N(n)}z^{\alpha(n)}
  =\sum_{k=0}^dc_k\lambda^k ,
\]
so $P_z$ is a polynomial of degree at most $d$. For $|\lambda|\le1$ we have $T_{N,\lambda}z\in B_{c_0}$, so
$|P_z|\le\norminf h$ on $\cl\D$, and the Cauchy inequalities give $|c_k|\le\norminf h$. Hence
\[
  |H(z)-H(T_{N,r}z)|=|P_z(1)-P_z(r)|\le\sum_{k=1}^d(1-r^k)|c_k|
  \le\frac{d(d+1)}2(1-r)\norminf h .
\]
Both sides of this inequality are continuous in $z\in B_{c_0}$, and the points with finitely
many non-zero coordinates are dense in $B_{c_0}$, so it holds for every $z\in B_{c_0}$. Thus
$$\norminf{h-D_{N,r}h}\le\frac{d(d+1)}2(1-r)\norminf h \xrightarrow[]{r\to1^-}0$$ for every $N$ with
$p_N\ge q$, and $h\in\mathcal Z$. Moreover, $\mathcal Z$ is a subalgebra of $\Hi$: it is clearly a subspace
(take the larger of the two $N_0$), and since $D_{N,r}$ is multiplicative and contractive,
\[
  \norminf{h_1h_2-D_{N,r}(h_1h_2)}\le\norminf {h_1}\,\norminf{h_2-D_{N,r}h_2}
  +\norminf{h_1-D_{N,r}h_1}\,\norminf {h_2} .
\]
Therefore $\mathcal Z$ contains the algebra generated by the generators of $G'$, which is
dense in $G'$. 

Now let $h\in G'$ and $\varepsilon>0$, choose $h_0\in\mathcal Z$ with
$\norminf{h-h_0}<\varepsilon$, and let $N_0$ be as in the definition of $\mathcal Z$ for $h_0$.
For $N\ge N_0$, since $D_{N,r}$ is a contraction,
\[
  \norminf{h-D_{N,r}h}\le2\norminf{h-h_0}+\norminf{h_0-D_{N,r}h_0},
\]
so $\limsup_{r\to1^-}\norminf{h-D_{N,r}h}\le2\varepsilon$ for every $N\ge N_0$.
\end{proof}

For the example of \ref{pic:c}, let
\[
  \gamma(z)=\sum_{n\in\N}2^{-n}z_n
  \qquad\text{and}\qquad
  g(w)=\exp\Bigl(\frac{w+1}{w-1}\Bigr).
\]

\begin{proposition}\label{prop:Ginv}
Let $f$ be the Dirichlet series with lift $F=g\circ\gamma$, that is,
\[
  f(s)=g\Bigl(\sum_{n\in\N}2^{-n}p_n^{-s}\Bigr).
\]
Then $f\in\Hi$ and $f\in\Cinv\setminus G'$.
\end{proposition}

\begin{proof}
The function $g$ is holomorphic on $\C\setminus\{1\}$ and $|g|\le1$ on
$\cl\D\setminus\{1\}$, and $\gamma$ maps the open unit ball of $c_0$ into $\D$. Hence $F$ is
holomorphic on $B_{c_0}$ with $|F|\le1$, and it is the lift of some $f\in\Hi$ with
$\norminf f\le1$. On the closed unit ball of $\ell_\infty$ we have $|\gamma|\le1$, and
$\gamma(z)=1$ only for $z=\mathbf 1:=(1,1,\dots)$ (if $\gamma(z)=1$, then
$\sum_n2^{-n}\Rea z_n=1$, which forces $\Rea z_n=1$ and hence $z_n=1$ for every $n \in \N$). Hence
$|g\circ\gamma|^2$ is continuous on $\T^\infty\setminus\{\mathbf 1\}$, with values in
$[0,1]$.

Let us show that $f\in\Car$. For $\sigma>0$ put
$\gamma_\sigma(w)=\sum_n2^{-n}p_n^{-\sigma}w_n$, so that $F_\sigma=g\circ\gamma_\sigma$ (see
Section~\ref{sec:prelim}). As $\sigma\to0^+$, we have $\gamma_\sigma(w)\to\gamma(w)$ for every
$w\in\T^\infty$, hence $|F_\sigma|^2\to |g\circ\gamma|^2$ on $\T^\infty\setminus\{\mathbf 1\}$, and by
dominated convergence
\[
  \normd f^2=\lim_{\sigma\to0^+}\sum_n|a_n|^2n^{-2\sigma}
  =\lim_{\sigma\to0^+}\int_{\T^\infty}|F_\sigma|^2\,dm=\int_{\T^\infty} |g\circ\gamma|^2\,dm .
\]
Moreover, since $\om_t=\mathbf 1$ only for $t=0$, for $t\ne0$ we get, by \eqref{eq:fsigma}, $$f(it)=\lim_{\sigma\to0^+}F_\sigma(\om_t)=\lim_{\sigma\to0^+}g(\gamma_\sigma(\om_t))=g(\gamma(\om_t)),$$ so
$|f(it)|^2=|g\circ\gamma(\om_t)|^2$. Given $\varepsilon>0$, let $\phi\colon\T^\infty\to[0,1]$ be a continuous
function, depending only on the first coordinate, which equals $1$ on a neighbourhood of
$\mathbf 1$ and satisfies $\int_{\T^{\infty}}\phi\,dm<\varepsilon$. Then $(1-\phi)|g\circ\gamma|^2$ extends continuously to
$\T^\infty$ and $|g\circ\gamma|^2\le(1-\phi)|g\circ\gamma|^2+\phi$, so Lemma~\ref{lem:KW} gives
\[
  \limsup_{T\to\infty}\Mt{f;2}\le\int_{\T^\infty}(1-\phi)|g\circ\gamma|^2\,dm+\int_{\T^\infty}\phi\,dm
  \le\normd f^2+\varepsilon .
\]
Hence $f\in\Car$ by Proposition~\ref{prop:onesided}. For a character $\chi$, the lift of
$f_\chi$ is $z \mapsto F(\chi z)$, where $\chi z := (\chi (p_k)z_k)_{k \in \N}$, which is continuous on $\T^\infty$ except at the point
$\bar\chi$, and the orbit $\om_t$ passes through $\bar\chi$ for at most one $t$. The same
argument gives $f_\chi\in\Car$, so $f\in\Cinv$.

On the other hand, we show that
\begin{equation}\label{eq:notflat}
  \limsup_{r\to1^-}\norminf{f-D_{N,r}f}\ge e^{-1}\qquad\text{for every }N.
\end{equation}
Indeed, for $k\ge3$ let $b_k=\frac{k}{k+2i}$ and $c_k=b_k/(1-2^{-k})$, and let $y^{(k)}$ be
the point whose first $k$ coordinates are equal to $c_k$ and whose other coordinates vanish.
Since $$|b_k|^2=1-\frac4{k^2+4}<1-2^{1-k}<(1-2^{-k})^2$$ for $k\ge3$, we have $|c_k|<1$, so
$y^{(k)}\in B_{c_0}$. Moreover $\gamma(y^{(k)})=b_k$ and $\frac{b_k+1}{b_k-1}=-1+ik$, so that
$|F(y^{(k)})|=|g(b_k)|=e^{-1}$. Now fix $N$ and $r\in(0,1)$. For $k>N$, the first $N$
coordinates of $T_{N,r}y^{(k)}$ are equal to $c_k$, the next $k-N$ are equal to $rc_k$, and
the others vanish, so
\[
  \gamma\bigl(T_{N,r}y^{(k)}\bigr)=c_k\bigl[(1-2^{-N})+r(2^{-N}-2^{-k})\bigr]
  \xrightarrow[k\to\infty]{}x_{N,r}:=1-(1-r)2^{-N}\in(0,1),
\]
because $c_k\to1$. Since $g$ is continuous at $x_{N,r}$, we get
\[
  \norminf{f-D_{N,r}f}\ge\limsup_{k\to\infty}\bigl|F(y^{(k)})-F(T_{N,r}y^{(k)})\bigr|
  \ge e^{-1}-g(x_{N,r}).
\]
As $r\to1^-$ we have $x_{N,r}\to1^-$ and $g(x_{N,r})\to0$, which gives \eqref{eq:notflat}. By Lemma~\ref{lem:propG'}, we conclude that $f\notin G'$.
\end{proof}

This completes the proof of Theorem~\ref{thm:picture}. We end this paper with the following direct consequence of \ref{pic:d}.

\begin{corollary}\label{cor:notinv}
No family of elements of $\Hi$ which is invariant under the maps $f\mapsto f_\chi$ generates
$\Car$ as a closed algebra. In particular, no family of sets $A\subset\N$ can describe $\Car$
as the closed algebra generated by the corresponding spaces $\Hi(A)$.
\end{corollary}

\begin{proof}
Each automorphism $f\mapsto f_\chi$ preserves such a family, and hence the closed algebra it
generates, which therefore cannot be $\Car$.
\end{proof}

\section{Other exponents}\label{sec:exponents}

In this section we show that the exponent $2$ in the definition of $\Car$ plays no role.

\begin{proposition}\label{prop:otherexponents}
For $f\in\Hi$ the following are equivalent:
\begin{enumerate}[label=(\roman*)]
\item\label{exp:i} $f\in\Car$;
\item\label{exp:ii} $\lim_{T \to \infty} \Mt{f;p}=\normp fp^{\,p}$ for some $p\in[1,\infty)$;
\item\label{exp:iii} $\lim_{T \to \infty} \Mt{f;p}=\normp fp^{\,p}$ for every $p\in(0,\infty)$.
\end{enumerate}
\end{proposition}

The tool is the coefficient formula against continuous weights, Lemma~\ref{lem:coefw}.

Proposition~\ref{prop:onesided} states that, for every $f \in \Hi$,
\[
  \liminf_{T \to \infty} \Mt{f;2}\ge\normp f2^{\,2},
\]
and it is a key tool for proving that a function belongs to the Carlson class. The same result holds if we replace $2$ by any $p \in (0,+\infty)$, and it can be proved using the Poisson integral representation. For $p\ge1$ it can also be deduced from the Littlewood--Paley formulas of Brevig, Kouroupis and Perfekt \cite[Theorem~1.4 and Corollary~1.2]{BKP25}. Below we give an alternative proof for the case $p \in [1,+\infty)$.

\begin{proposition}\label{prop:onesidedp}
For every $f\in\Hi$ and $p \in [1,+\infty)$ we have
\[
  \liminf_{T \to \infty} \Mt{f;p}\ge\normp fp^{\,p}.
\]
\end{proposition}

\begin{proof}
    Let $p'$ be the conjugate exponent of $p$, and let $g \in C(\T^\infty)$ with $\|g\|_{p'} \leq 1$. By H\"older's inequality,
    \[
     \left|\frac1{2T}\int_{-T}^T\overline{g(\om_t)}f(it)\,dt\right| \leq \left(\frac1{2T}\int_{-T}^T |g(\om_t)|^{p'}\,dt \right)^{1/p'} \Mt{f;p}^{1/p}\,,
    \]
    with the obvious modification if $p=1$. By Lemmas~\ref{lem:coefw} and~\ref{lem:KW} we have
    \[
     \left|\int_{\T^\infty} \overline{g (w)}\,F^*(w)\,d w\right| \leq \|g\|_{p'} \, \liminf_{T \to \infty}\Mt{f;p}^{1/p} \leq \liminf_{T \to \infty}\Mt{f;p}^{1/p}\,.
    \]
    The supremum of the left-hand side over all $g \in C(\T^\infty)$ with $\|g\|_{p'} \leq 1$ is $\|F^*\|_p$: for $p>1$ because continuous functions are dense in $L^{p'}(\T^\infty)$, and for $p=1$ because the function $u=F^*/|F^*|$ (with $u=1$ where $F^*=0$) is the limit in $L^1(\T^\infty)$ of continuous functions $g$ with $|g|\le1$. We conclude that
    \[
      \|F^*\|_p \leq \liminf_{T \to \infty}\Mt{f;p}^{1/p}\, .
    \]
\end{proof}

\begin{proof}[Proof of Proposition~\ref{prop:otherexponents}]
\ref{exp:i}$\Rightarrow$\ref{exp:iii}. Let $(S_K)_{K\in\N}$ be as in Lemma~\ref{lem:fejer}. By Proposition~\ref{prop:char}\ref{char:iii}, $\normB{f-S_K}2\to0$. Since $|f(it)-S_K(it)|\le2\|f\|_\infty$, it follows that $\normB{f-S_K}p\to0$ for every $p\in(0,\infty)$: for $p\le2$ by Hölder's inequality, and for $p>2$ because $|f-S_K|^p\le(2\|f\|_\infty)^{p-2}|f-S_K|^2$.

Fix $p\in(0,\infty)$. Recall that $\Mt{S_K;p}\to\normp{S_K}p^{\,p}$ by Lemma~\ref{lem:KW}, since $|S_K(it)|^p$ is a continuous function of $\om_t$. If $p\ge1$, Minkowski's inequality in $L^p([-T,T],dt/2T)$ gives
\[\limsup_{T\to\infty}\bigl|\Mt{f;p}^{1/p}-\normp{S_K}{p}\bigr|\le\normB{f-S_K}{p}.
\]
If $0<p<1$, the inequality $\bigl||x|^p-|y|^p\bigr|\le|x-y|^p$ for $x,y\in\C$ gives
\[
\bigl|\Mt{f;p}-\Mt{S_K;p}\bigr|\le\Mt{f-S_K;p},\]
so
\[\limsup_{T\to\infty}\bigl|\Mt{f;p}-\normp{S_K}{p}^{\,p}\bigr|\le\normB{f-S_K}{p}^{\,p}.
\]
In both cases, letting $K\to\infty$ we obtain $\lim_{T\to\infty}\Mt{f;p}=\normp fp^{\,p}$, which is \ref{exp:iii}.

Clearly \ref{exp:iii}$\Rightarrow$\ref{exp:ii}.

\smallskip
Now assume that \ref{exp:ii} holds for some $p\in[1,\infty)$ and let us show that \ref{exp:i} holds, with an argument that depends on the range of $p$.

For $p>1$ we use the uniform convexity of $L^p$ through Clarkson's inequalities. Let $(S_K)_{K\in\N}$ be the sequence of Dirichlet polynomials given by Lemma~\ref{lem:fejer}, so that $\|S_K\|_\infty\le\|f\|_\infty$ and $S_K\to f$ in $\mathcal{H}_p$. We show that
\[
\normB{f-S_K}{p}\xrightarrow[K\to\infty]{}0.
\]
This is enough: since $\normB{\cdot}1\le\normB{\cdot}p$ by Hölder's inequality, we then have $\normB{f-S_K}1\to0$, and $f\in\Car$ by Proposition~\ref{prop:char}\ref{char:iv}.

\smallskip
\noindent\emph{Case $p\ge2$.} By Clarkson's inequality in $L^p([-T,T],dt/2T)$,
\begin{align*}
&\Mt{f-S_K;p} =\frac{1}{2T}\int_{-T}^{T}|f(it)-S_K(it)|^p\,dt\\
&\le 2^{p-1}\Bigl(\frac{1}{2T}\int_{-T}^{T}|f(it)|^p\,dt+\frac{1}{2T}\int_{-T}^{T}|S_K(it)|^p\,dt\Bigr) -\frac{1}{2T}\int_{-T}^{T}|f(it)+S_K(it)|^p\,dt\\
&=2^{p-1}\bigl(\Mt{f;p}+\Mt{S_K;p}\bigr)-\Mt{f+S_K;p}.
\end{align*}
Taking $\limsup_{T\to\infty}$, and using \ref{exp:ii} and Proposition~\ref{prop:onesidedp}, we get
\[
\normB{f-S_K}{p}^{\,p}=\limsup_{T\to\infty}\Mt{f-S_K;p}
\le 2^{p-1}\bigl(\normp fp^{\,p}+\normp{S_K}{p}^{\,p}\bigr)-\normp{f+S_K}{p}^{\,p}.
\]
Since $\normp{S_K}{p}\to\normp fp$ and $\normp{f+S_K}{p}\to\normp{2f}{p}=2\normp fp$, the right-hand side tends to
\[
2^{p-1}\cdot2\,\normp fp^{\,p}-2^p\,\normp fp^{\,p}=0
\]
as $K\to\infty$. Hence $\normB{f-S_K}{p}\to0$.

\smallskip
\noindent\emph{Case $1<p<2$.} Let $p'=p/(p-1)$. In this range, Clarkson's inequality in $L^p([-T,T],dt/2T)$ gives
\begin{align*}
&\Mt{f-S_K;p}^{p'/p}
=\Bigl(\frac{1}{2T}\int_{-T}^{T}|f(it)-S_K(it)|^p\,dt\Bigr)^{p'/p}\\
&\le 2\Bigl(\frac{1}{2T}\int_{-T}^{T}|f(it)|^p\,dt+\frac{1}{2T}\int_{-T}^{T}|S_K(it)|^p\,dt\Bigr)^{p'-1}
-\Bigl(\frac{1}{2T}\int_{-T}^{T}|f(it)+S_K(it)|^p\,dt\Bigr)^{p'/p}\\
&=2\bigl(\Mt{f;p}+\Mt{S_K;p}\bigr)^{p'-1}-\Mt{f+S_K;p}^{p'/p}.
\end{align*}
Taking $\limsup_{T\to\infty}$, and using again \ref{exp:ii} and Proposition~\ref{prop:onesidedp}, we get
\[
\normB{f-S_K}{p}^{\,p'}\le 2\bigl(\normp fp^{\,p}+\normp{S_K}{p}^{\,p}\bigr)^{p'-1}-\normp{f+S_K}{p}^{\,p'}.
\]
As $K\to\infty$, the right-hand side tends to
\[
2\bigl(2\normp fp^{\,p}\bigr)^{p'-1}-\bigl(2\normp fp\bigr)^{p'}
=2^{p'}\normp fp^{\,p(p'-1)}-2^{p'}\normp fp^{\,p'}=0,
\]
because $p(p'-1)=p'$. Hence $\normB{f-S_K}{p}\to0$ in this case as well.

\smallskip
\noindent\emph{Case $p=1$.} Since $L^1$ is not uniformly convex, Clarkson's inequalities are not available, and we align phases instead. Let $u\in L^\infty(\T^\infty)$ be given by
\[
u(w)=
\begin{cases}
\dfrac{F^*(w)}{|F^*(w)|} & \text{if } F^*(w)\neq 0,\\[2ex]
1 & \text{otherwise,}
\end{cases}
\]
and let $\phi_n\in C(\T^\infty)$, with $|\phi_n(w)|\le 1$ for all $w\in\T^\infty$, be such that $\phi_n\to u$ in $L^1(\T^\infty)$ (approximate $u$ in $L^1$ by continuous functions and compose them with the retraction $z\mapsto z/\max\{1,|z|\}$).

Fix $n$ and $t$ such that $f(it)$ exists. Using the identities
$|\zeta|^2-\Rea(\zeta^2)=2(\operatorname{Im}\zeta)^2$ and $(\operatorname{Im}\zeta)^2=|\zeta|^2-(\Rea\zeta)^2$,
valid for every $\zeta\in\C$, we get
\begin{align*}
&|f(it)|^2-\Rea\bigl(\overline{\phi_n(\om_t)}^{\,2}f(it)^2\bigr)\\
&\qquad=|f(it)|^2\bigl(1-|\phi_n(\om_t)|^2\bigr)+2\bigl(\operatorname{Im}\bigl(\overline{\phi_n(\om_t)}f(it)\bigr)\bigr)^2\\
&\qquad\le|f(it)|^2\bigl(1-|\phi_n(\om_t)|^2\bigr)+2\Bigl(|f(it)|^2-\bigl(\Rea\bigl(\overline{\phi_n(\om_t)}f(it)\bigr)\bigr)^2\Bigr)\\
&\qquad\le|f(it)|^2\bigl(1-|\phi_n(\om_t)|^2\bigr)+4|f(it)|\Bigl(|f(it)|-\Rea\bigl(\overline{\phi_n(\om_t)}f(it)\bigr)\Bigr)\\
&\qquad\le\norminf f^2\bigl(1-|\phi_n(\om_t)|^2\bigr)+4\norminf f\Bigl(|f(it)|-\Rea\bigl(\overline{\phi_n(\om_t)}f(it)\bigr)\Bigr),
\end{align*}
where in the last three steps we used that $|\phi_n(\om_t)|\le1$, so that
$\bigl|\overline{\phi_n(\om_t)}f(it)\bigr|\le|f(it)|$.
We average over $[-T,T]$ and let $T\to\infty$. By Lemma~\ref{lem:coefw} applied to $f^2$ (whose boundary function is $(F^*)^2$), the mean of $\Rea\bigl(\overline{\phi_n(\om_t)}^{\,2}f(it)^2\bigr)$ tends to $\Rea\int\overline{\phi_n}^{\,2}(F^*)^2\,dm$; by Lemma~\ref{lem:KW}, the mean of the first term on the right-hand side tends to $\norminf f^2\int(1-|\phi_n|^2)\,dm$; and by \ref{exp:ii} with $p=1$ and Lemma~\ref{lem:coefw}, the mean of the second tends to $4\norminf f\bigl(\normp f1-\Rea\int\overline{\phi_n}F^*\,dm\bigr)$. Therefore
\begin{multline*}
\limsup_{T\to\infty}\Mt{f;2}\le\Rea\int_{\T^\infty}\overline{\phi_n}^{\,2}(F^*)^2\,dm+\norminf f^2\int_{\T^\infty}\bigl(1-|\phi_n|^2\bigr)\,dm\\
+4\norminf f\Bigl(\normp f1-\Rea\int_{\T^\infty}\overline{\phi_n}\,F^*\,dm\Bigr).
\end{multline*}
Now let $n\to\infty$. Since
\[
\overline u^{\,2}(F^*)^2=|F^*|^2\qquad\text{and}\qquad\overline u\,F^*=|F^*|,
\]
and since $|\phi_n^2-u^2|\le2|\phi_n-u|$ and $1-|\phi_n|^2\le2(|u|-|\phi_n|)\le2|u-\phi_n|$, the right-hand side tends to $\int|F^*|^2\,dm=\normd f^2$. Thus $\limsup_T\Mt{f;2}\le\normd f^2$, and Proposition~\ref{prop:onesided} gives $f\in\Car$.
\end{proof}

\begin{remark}\label{rem:Lp}
(a) If $f\in\Car$, more is true: by Proposition~\ref{prop:char}\ref{char:v} and Lemma~\ref{lem:KW} (approximating $f$ by $f_\sigma$), for every continuous $u$ on
$\{|z|\le\norminf f\}$ the means $\frac1{2T}\int_{-T}^Tu(f(it))\,dt$ converge to
$\int_{\T^\infty}u(F^*)\,dm$. The case $u(z)=|z|^p$ is \ref{exp:iii}.

(b) The proof of \ref{exp:ii}$\Rightarrow$\ref{exp:i} uses $p\ge1$ in an essential way (duality
in Proposition~\ref{prop:onesidedp}, and convexity). It is natural to ask whether the identity
$\lim_T\Mt{f;p}=\normp fp^{\,p}$ for a single $p\in(0,1)$ also implies $f\in\Car$. It actually does, but our proof is involved, and we prefer to present it in a forthcoming paper. 

\end{remark}

\section*{Declaration of AI use}

The main ideas and the line of research of this paper predate and are independent of the use of AI tools. The authors used Claude (Anthropic) for bibliographic search, for checking and polishing some of the proofs and for improving the organization and the English of the manuscript. Regarding mathematical discussions, it helped us to improve notations and certain results. In some cases, the AI proposed more general results whose proofs we verified, but which were more involved and obscure.  We judged that the added complexity in the statements and proofs would not benefit the reader, so we present our own cleaner versions and comment on how the results extend. All AI-assisted material was checked by the authors, who take full responsibility for the content of this paper.

\providecommand{\bysame}{\leavevmode\hbox to3em{\hrulefill}\thinspace}

\end{document}